\documentclass[11pt,a4paper]{article}
\usepackage[a4paper,margin=2.0cm]{geometry}
\usepackage{amsmath,amssymb,amsthm}
\usepackage{esint}
\usepackage[T1]{fontenc}
\usepackage{array}
\usepackage{float}
\usepackage[colorlinks=true,linkcolor=black,citecolor=black,urlcolor=black,
  pdftitle={Sliced and classical Wasserstein distances: Explicit H\"older bounds under moment assumptions}]{hyperref}
\usepackage{orcidlink}
\usepackage{atbegshi}
\allowdisplaybreaks
\numberwithin{equation}{section}
\theoremstyle{plain}
\newtheorem{theorem}{Theorem}[section]
\newtheorem{proposition}[theorem]{Proposition}
\newtheorem{lemma}[theorem]{Lemma}

\theoremstyle{remark}
\newtheorem{remark}[theorem]{Remark}

\newcommand{\SW}{\mathcal{S}\mathcal{W}}
\newcommand{\R}{\mathbb R}
\newcommand{\Sph}{\mathbb S}
\newcommand{\supp}{\operatorname{supp}}
\newcommand{\Lip}{\operatorname{Lip}}
\newcommand{\Cpl}{\mathrm{\Pi}}
\newcommand{\dd}{\,\mathrm d}
\newcommand{\mom}{\mathrm m}
\newcommand{\doiurl}[1]{\url{https://doi.org/#1}}

\begin{document}
\AtBeginShipoutFirst
{
\begin{tikzpicture}[remember picture, overlay]
\node[anchor=north west, xshift=2.0cm, yshift=-1.5cm] at (current page.north west){
\includegraphics[width=1.8cm]{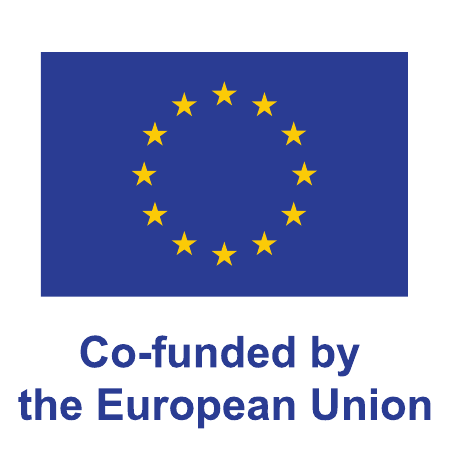}  
};
\end{tikzpicture}
}

\title{Sliced and classical Wasserstein distances:\\ Explicit H\"older bounds under moment assumptions}
\author{Gerardo Barrera~\orcidlink{0000-0002-8012-2600}\thanks{Center for Mathematical Analysis, Geometry and Dynamical Systems (CAMGSD), Mathematics Department, Instituto Superior T\'ecnico, Universidade de Lisboa, Lisboa, Portugal.
ORCID: \href{https://orcid.org/0000-0002-8012-2600}{\nolinkurl{https://orcid.org/0000-0002-8012-2600}}.
\href{mailto:gerardo.barrera.vargas@tecnico.ulisboa.pt}{gerardo.barrera.vargas@tecnico.ulisboa.pt}.}
\and
Michael A. H\"ogele~\orcidlink{0000-0001-5744-0494}\thanks{Departamento de Matem\'aticas, Universidad de los Andes, Bogot\'a, Colombia.
ORCID: \href{https://orcid.org/0000-0001-5744-0494}{\nolinkurl{https://orcid.org/0000-0001-5744-0494}}.
\href{mailto:ma.hoegele@uniandes.edu.co}{ma.hoegele@uniandes.edu.co}.}}
\date{\today}
\maketitle

\begin{abstract}
We establish explicit upper bounds for the Wasserstein distance $\mathcal W_r$ in terms of the sliced Wasserstein distance $\SW_r$, which averages the one-dimensional Wasserstein distances of the projections of two probability measures in $\mathbb{R}^d$ over all directions.
Assuming only a finite absolute moment of order $p>r\geq 1$, the first two main results state
the
H\"older-type bound
\[
\mathcal W_r(\mu,\nu)\le C\,K^{1-\gamma}\,\SW_r(\mu,\nu)^{\gamma},\qquad\gamma=\frac{p-r}{d\,r\,(p-1)}, \qquad d\geq 2,
\]
where $K$ is the larger $p$-th moment norm and the constant $C$ is explicit including a fixed  mollifier.
For $r=1$ the exponent is $\gamma=1/d$ for every $p>1$ and cannot be improved due to recent results of Carlier, Figalli, M\'erigot, and Wang and of Zighem. The proof combines the disintegration of the $\mathcal{W}_1$-duality formula in terms of the Radon transform of a Lipschitz test function with an $L^1$ filter kernel, and it localizes and mollifies the test function on dyadic shells individually before global summation. For compactly supported laws, the same method recovers the exponent and quantifies the constant of Carlier, Figalli, M\'erigot, and Wang explicitly.  The third main result combines the same technique with a Fourier estimate and shows that in the same setting it follows for all $p>1$
\[
\mathcal W_1(\mu,\nu)\le C\,K^{\frac{d}{d+2}}\mathcal{Q}(\mu,\nu)^{\frac{2}{d+2}}, \qquad  d\geq 1,
\]
where $\mathcal{Q}$ is the max-sliced distance, the quadratic sliced distance, or a Fourier-based distance. By a recent result of Niles-Weed and Shkrob the exponent $\frac{2}{d+2}$ is optimal for every $d\geq 2$.
\end{abstract}

\noindent{\small\emph{Keywords:} sliced Wasserstein distance, optimal transport, Radon transform, Fourier slice theorem, H\"older stability, max-sliced Wasserstein distance, Fourier-based distance.\\
\emph{MSC2020 subject classifications:} 49Q22, 44A12, 46E27, 60B10, 60E10.}

\section{Introduction}\label{sec:intro}

\subsection{Exposition}\label{ss:expo}
For $d\ge1$ and $p\ge1$, let $\mathcal P_p(\R^d)$ denote the set of probability measures on $\R^d$ with finite $p$-th absolute moment, and let $\mathcal W_p$ be the Wasserstein distance of order $p$ given in \eqref{e:Wp}, see \cite{Figalli,Santambrogio,Villani2009}. These distances are fundamental in optimal transport and are widely used in data science, machine learning, and image processing \cite{Panaretos2020,Peyreeee}. In one dimension, $\mathcal W_p$ admits an explicit formula in terms of quantile functions and is cheap to compute. In higher dimensions, this is not the case in general. One can instead project the measures onto lines and average the resulting directional one-dimensional distances. This defines the \emph{sliced Wasserstein distance} \cite{BRPP15,Bonnotte,RPC10,RPDB}
\begin{equation*}
\SW_p(\mu,\nu):=\Big[\fint_{\Sph^{d-1}}\mathcal W_p\big(\mu^\theta,\nu^\theta\big)^p\dd\theta\Big]^{1/p},
\end{equation*}
where $\Sph^{d-1}$ denotes the unit sphere of $\R^d$, $\fint_{\Sph^{d-1}}\cdots\dd\theta$ denotes the average with respect to the surface measure $\dd\theta$ on $\Sph^{d-1}$, see Subsection~\ref{sec:prelim}, and, for every $p\ge1$, all $\mu,\nu\in\mathcal P_p(\R^d)$, and every $\theta\in\Sph^{d-1}$,
\begin{equation}\label{e:push}
\mu^\theta:=(\theta^*)_\#\mu,\qquad\mbox{ where }\quad \theta^*(x):=\langle\theta,x\rangle\quad\mbox{ for all } x\in\R^d,
\end{equation}
denotes the push-forward measure of $\mu$ under the map $\theta^*$, and $\langle\cdot,\cdot\rangle$ denotes the Euclidean inner product on $\R^d$.
For completeness, we show the basic properties of $\SW_p$ in Appendix~\ref{sec:basic}. In particular, for every $p\geq 1$ and all $\mu,\nu\in\mathcal P_p(\R^d)$
\begin{equation*}
\SW_p(\mu,\nu)^p\le \kappa_{d,p}\cdot \mathcal W_p(\mu,\nu)^p,
\end{equation*}
where $0<\kappa_{d,p}\leq 1$ is given in \eqref{e:cdp}.
Moreover, for every fixed $p\geq 1$ we have
\begin{equation*}
\lim_{d\to\infty}d^{p/2}\kappa_{d,p}=\frac{2^{p/2}\Gamma(\frac{p+1}2)}{\sqrt\pi},
\end{equation*}
that is, $\kappa_{d,p}$ is of order $d^{-p/2}$ as $d\to\infty$. Here $\Gamma$ denotes the Euler Gamma function.

An introduction to sliced optimal transport is given in \cite{Ngu25}, see also \cite{Aur24} for relations between the Radiant formula and the sliced Wasserstein distance.
Sliced Wasserstein distances are used, for instance, to construct positive definite kernels on probability distributions in \cite{KZR16} and for non-rigid point cloud registration in \cite{LZ17}.
Properties of the sliced Wasserstein distance between discrete measures, viewed as a loss function of the support points, are studied in \cite{TFD24b}.
Sliced optimal transport for probability measures on the sphere $\Sph^2$ is studied in \cite{QBS23}.
If the $p$-th power average over the uniform directions is replaced by the respective supremum, one obtains  the so-called max-sliced Wasserstein distance, which is used in \cite{Deshpande} for generative modeling in machine learning, see also \cite{PC19} for a related distance based on projections onto subspaces of dimension $k\ge1$. Statistical properties of sliced Wasserstein distances are studied in \cite{MBW22,NDCKSS20,NGSK22}, see also \cite{Che26} for bounds on feature sliced Wasserstein discrepancies via generic chaining, those of the max-sliced Wasserstein distance in \cite{Boe26,HRW26}, and the geometry of the sliced Wasserstein space in \cite{PS25}. In particular, for suitable absolutely continuous probability measures $\mu$ and $\nu$ whose densities are bounded away from zero and infinity on a bounded convex domain, $\SW_2(\mu,\nu)$ is comparable to the norm of $\mu-\nu$ in the homogeneous Sobolev space $\dot H^{-(d+1)/2}(\R^d)$, see \cite{PS25}. The long-time behavior of the sliced Wasserstein flow is studied in \cite{CS25}.

The reverse comparison, that is, an upper bound of $\mathcal W_p$ in terms of $\SW_p$, is more fragile and considerably harder to obtain.
By the Cram\'er--Wold theorem \cite{CW36}, a Borel probability measure on $\R^d$ is determined by its one-dimensional projections, and such an upper bound quantifies this fact.
Such bounds are typically nonlinear and become increasingly less meaningful for high dimensions. Indeed, by \cite[Corollary~1.2]{Zighem}, for every $d\ge2$ and every $p\ge1$ the distances $\mathcal W_p$, $\SW_p$, and the max-sliced Wasserstein distance of order $p$ are pairwise not bi-Lipschitz equivalent, even on the set of probability measures supported in the unit ball, see also \cite{BayGuo,Hop24,KT} for earlier results in this direction. Bounds on distances between probability measures in terms of distances between their one-dimensional projections go back to \cite{HQ85}, where they are derived from the continuity of the inverse Radon transform.
For finitely many projections, \cite[Theorem~2]{TFD24} shows that every fixed discrete probability measure on $\R^d$ is almost surely determined by its images under finitely many random linear maps $P_i:\R^d\to\R^{d_i}$ with $\sum_i d_i>d$, whose rows are independent and drawn from a common law that gives no mass to hyperplanes.

Bonnotte \cite{Bonnotte} establishes bounds of the type \eqref{e:CFMW} for
measures supported in a fixed ball. Bobkov and G\"otze \cite{BG24} obtain an upper bound similar to \eqref{e:CFMW} in terms of the max-sliced Wasserstein distance on $\mathcal P_p(\R^d)$ for every $p>1$, see also \cite{BG26} for Zolotarev distances. Recently, Carlier, Figalli, M\'erigot, and Wang \cite{D} establish
\eqref{e:CFMW} for
measures supported in a fixed ball with an optimal exponent $1/d$.
More precisely,
in \cite[Theorem~2.1]{D} it is shown that for every $d\ge2$ there exists a constant  $c_d\in(0,\infty)$, depending only on $d$, such that for every $R>0$ and all probability measures $\mu,\nu$ supported in the closed Euclidean ball $B_R:=\{x\in\R^d:|x|\le R\}$ of radius $R$ centered at the origin, where $|\cdot|$ denotes the Euclidean norm on $\R^d$,
\begin{equation}\label{e:CFMW}
\mathcal W_1(\mu,\nu)\le c_d\,R^{\frac{d-1}d}\,\SW_1(\mu,\nu)^{\frac1d},
\end{equation}
and in \cite[Section~2.5]{D} it is shown that for every $d\ge3$ the exponent $\frac1d$ in \eqref{e:CFMW} cannot be improved. Their extension to exponential moments \cite[Corollary~2.2]{D} is stated for odd dimensions and includes a logarithmic prefactor.

For measures supported in a fixed ball, the optimal exponents are determined in \cite{Zighem} for every order $r\ge1$. More precisely, for every $d\ge2$ and every $r\ge1$, let $\alpha_r$ be the supremum of all $\alpha\ge0$ for which there exists a constant $C>0$ such that
\begin{equation*}
\mathcal W_r(\mu,\nu)\le C\,\SW_r(\mu,\nu)^{\alpha}\qquad\mbox{ for all probability measures }\mu,\nu\mbox{ supported in }B_1.
\end{equation*}
By \cite[Theorem~1.1]{Zighem}, for every $d\ge2$ and every $r\ge1$,
\begin{equation}\label{e:Zighem}
\alpha_r=\begin{cases}\dfrac{r}{d+2r-2}&\mbox{ if }1\le r<2,\\[3mm]\dfrac2{d+2}&\mbox{ if }2\le r<\dfrac{d+2}2,\\[3mm]\dfrac1r&\mbox{ if }r\ge\dfrac{d+2}2,\end{cases}
\end{equation}
and the supremum is attained whenever $r\ne\frac{d+2}2$. In particular, $\alpha_1=\frac1d$, that is, for every $d\ge2$ the exponent $\frac1d$ in \eqref{e:CFMW} cannot be improved. All comparisons in \cite{Zighem} are stated for measures supported in a fixed ball, and the extension to measures with finitely many moments is mentioned as a further direction in \cite[Section~5]{Zighem}.

Under moment assumptions, Letrouit and M\'erigot \cite[Theorems~1.8 and~3.1]{LM} show that for every $d\ge2$, all $1\le r<p<\infty$, and every $R>0$ there exists a constant $C>0$, depending only on $d$, $r$, $p$, and $R$, such that for all $\mu,\nu\in\mathcal P_p(\R^d)$ whose $p$-th absolute moments are bounded by $R^p$
\begin{equation}\label{e:LM}
\mathcal W_r(\mu,\nu)\le C\,\SW_r(\mu,\nu)^{\beta},\qquad\mbox{ where }\quad \beta=\begin{cases}\dfrac{p-r}{r(dp-1)}&\mbox{ if $d$ is odd},\\[3mm]\dfrac{p-r}{r((d+1)p-1)}&\mbox{ if $d$ is even}.\end{cases}
\end{equation}

The first main result of this manuscript, Theorem~\ref{thm:main1}, shows that the exponent $\frac1d$ persists even on $\mathcal P_p(\R^d)$ for every $p>1$, in general for every dimension $d\ge2$ and without any logarithmic prefactors. We point out that all constants are explicit in terms of the moments, the dimension, and the order of the Wasserstein distance, up to two numerical constants $\Lambda$ and $A$ of a fixed mollifier, where $\Lambda\in(0,1]$ by \eqref{e:Lambda}, $A$ is given in \eqref{e:A}, and \eqref{e:unperturbed} gives an explicit bound for $A$.

The second main result, Theorem~\ref{thm:mainr}, extends Theorem~\ref{thm:main1} to the Wasserstein distance $\mathcal W_r$ of order $r\in[1,p)$. It follows from Theorem~\ref{thm:main1} by the interpolation argument of \cite[Lemma~3.3 and Corollary~3.4]{LM}, see Lemma~\ref{lem:W1Wr}. For every $d\ge2$ and all $1\le r<p<\infty$ the exponent $\gamma=\frac{p-r}{d\,r\,(p-1)}$ of Theorem~\ref{thm:mainr}, which equals $\frac1d$ for $r=1$, is strictly larger than the exponent $\beta$ in \eqref{e:LM}, since $d(p-1)<dp-1<(d+1)p-1$. For every $r>1$, the exponent $\alpha_r$ in \eqref{e:Zighem} is strictly larger than $\frac1{dr}$, which is the limit of $\gamma$ as $p\to\infty$. Hence, for $r>1$ and measures supported in a fixed ball, Theorem~\ref{thm:mainr} does not yield the optimal exponent. For $r>1$ and $p<\infty$, the optimal exponent in bounds of this type on $\mathcal P_p(\R^d)$ remains open, see also Remark~\ref{rem:truncation}.

The third main result, Theorem~\ref{thm:fourier}, combines the dyadic localization of Section~\ref{sec:proof1} with a Fourier estimate in the spirit of \cite[Lemmas~4.1 and~4.2]{BG24}, see also \cite{Bob16} for smoothing inequalities in terms of Fourier--Stieltjes transforms. For every $d\ge1$ and every $p>1$ it gives the exponent $\frac2{d+2}$ for the max-sliced distance, the quadratic sliced distance, and a Fourier-based distance. Bobkov and G\"otze \cite[Theorem~1.1]{BG24} obtain for the max-sliced distance under finite $p$-th moments the exponent
\begin{equation*}
\frac2{d\,p/(p-1)+2}<\frac2{d+2},
\end{equation*}
 and $\frac2{d+2}$ only in the limit $p\to\infty$. The question whether the exponent of \cite[Theorem~1.1]{BG24} is optimal is raised in \cite[Section~2]{BG24}. By \cite[Theorem~1.1]{NilesWeedShkrob2026}, for every $d\ge2$ the exponent $\frac2{d+2}$ cannot be improved, even for measures supported in the unit ball, see Remark~\ref{rem:fourieropt}. For measures supported in a fixed ball, the bound with the exponent $\frac2{d+2}$ for the quadratic sliced distance and the optimality of this exponent are also obtained in \cite[Remark~3.6]{Zighem}. For centered probability measures on $\R^d$ with uniformly bounded absolute moments of order $2+\rho$, $\rho>0$, \cite[Theorem~5.2]{TM26} bounds $\mathcal W_2$ from above by a constant times a power $q\in(0,\frac12]$ of the max-sliced Wasserstein distance of order two, where the constant and $q$ depend only on $d$, $\rho$, and the moment bound, see also Remark~\ref{rem:fourieropt}(e). Table~\ref{tab:lit} collects the comparisons between $\mathcal W_r$ and $\SW_r$ from the literature and the results of this manuscript.

\emph{Contributions.} The contributions of this manuscript are the following. First, Theorem~\ref{thm:main1} shows that for every $d\ge2$ and every $p>1$ the optimal exponent $\frac1d$ in \eqref{e:CFMW} persists on $\mathcal P_p(\R^d)$, with an explicit constant, in odd and even dimensions, and without a logarithmic prefactor. It improves the exponent $\beta$ in \eqref{e:LM} for $r=1$, and by \cite[Proposition~1.10]{LM} the assumption $p>1$ cannot be removed. Second, Theorem~\ref{thm:fourier} shows that for every $d\ge1$ and every $p>1$ the exponent $\frac2{d+2}$ holds on $\mathcal P_p(\R^d)$ for the max-sliced distance, the quadratic sliced distance, and the Fourier-based distance, with an explicit constant. This exponent does not depend on $p$, improves the exponent of \cite[Theorem~1.1]{BG24}, and is optimal for every $d\ge2$ by \cite[Theorem~1.1]{NilesWeedShkrob2026}. Third, Theorem~\ref{thm:compact} recovers \eqref{e:CFMW} with an explicit constant. Fourth, Theorem~\ref{thm:mainr} extends Theorem~\ref{thm:main1} to every order $r\in[1,p)$, and Remark~\ref{rem:truncation} shows that its exponent is not optimal for $r>1$ and large $p$. The main new ingredient of the proofs is the localization of the test function on dyadic shells, where each shell is mollified at its own scale. This removes the loss in the exponent caused by a single truncation radius, see Remark~\ref{rem:single}. In addition, the $L^1$ bound of Lemma~\ref{lem:kernel} for the filter kernel treats odd and even dimensions simultaneously.

\subsection{Main results}\label{ss:main}

For short, for every $p\ge1$ and all $\mu,\nu\in\mathcal P_p(\R^d)$ we set
\begin{equation}\label{e:Kdef}
\mom_p(\mu):=\int_{\R^d}|x|^p\dd\mu(x),\qquad K=K_p(\mu,\nu):=\max\{\mom_p(\mu),\mom_p(\nu)\}^{1/p}.
\end{equation}

\noindent The first main result  provides an upper bound for the Wasserstein distance of order one between distributions in $\mathcal P_p(\R^d)$ for $p>1$.
\begin{theorem}\label{thm:main1}
Let $d\ge2$ and $p>1$.
There exists a positive constant $F_{d,p}$
such that for all $\mu,\nu\in\mathcal P_p(\R^d)$ it follows that
\begin{equation}\label{e:main1}
\mathcal W_1(\mu,\nu)\le F_{d,p}\cdot K^{\frac{d-1}d}\cdot \SW_1(\mu,\nu)^{\frac{1}{d}},
\end{equation}
where $K=K_p(\mu,\nu)$ is given in \eqref{e:Kdef}, and $F_{d,p}$ is given in \eqref{eq:Fdp}.
\end{theorem}
\noindent The proof of Theorem~\ref{thm:main1} is given in Section~\ref{sec:proof1}.

\begin{remark}
The constant $F_{d,p}$ depends only on $d$ and $p$ and on the choice of a particular mollifier.
The mollifier $\phi$ is defined in Subsection~\ref{sec:kernel}. Moreover, for every fixed $d\ge2$ we have
\begin{equation}\label{e:Fdpasympt}
\limsup_{p\downarrow1}\,(p-1)F_{d,p}<\infty,
\end{equation}
that is, $F_{d,p}=O\big(\frac1{p-1}\big)$ as $p\downarrow1$.
The assumption $p>1$ cannot be removed. Indeed, by \cite[Proposition~1.10]{LM}, for every $d\ge2$ there exist sequences $(\mu_n)_{n\ge0}$ and $(\nu_n)_{n\ge0}$ in $\mathcal P_1(\R^d)$ with $\mom_1(\mu_n)=\mom_1(\nu_n)=1$ for every $n\ge0$ such that
\begin{equation*}
\liminf_{n\to\infty}\mathcal W_1(\mu_n,\nu_n)>0\qquad\mbox{ and }\qquad\lim_{n\to\infty}\SW_1(\mu_n,\nu_n)=0.
\end{equation*}
Hence, for $p=1$ the bound \eqref{e:main1} does not hold with any finite constant in place of $F_{d,p}$.

Note that the right-hand side of \eqref{e:main1} is nonlinear and the exponent diminishes inversely proportionally as the dimension grows.
\end{remark}

In the sequel, we generalize Theorem~\ref{thm:main1} to the Wasserstein distance $\mathcal W_r$ of any order $1\le r<p<\infty$ on $\mathcal P_p(\R^d)$.
\begin{theorem}\label{thm:mainr}
Let $d\ge2$ and $1\le r<p<\infty$.
We keep the notation of Theorem~\ref{thm:main1} and set
\begin{equation}\label{e:tauG}
\tau:=\frac{p-r}{p-1}\qquad \mbox{ and }\qquad H_{d,r,p}:= 2^{p(1-\tau)/r}\cdot F_{d,p}^{\tau/r}.
\end{equation}
Then for all $\mu,\nu\in\mathcal P_p(\R^d)$ it follows that
\begin{equation}\label{e:mainr}
\mathcal W_r(\mu,\nu)\le H_{d,r,p}\cdot K^{1-\gamma}\cdot \SW_r(\mu,\nu)^{\gamma},\qquad\mbox{ where }\quad \gamma=\frac{\tau}{dr}=\frac{p-r}{d\,r\,(p-1)}.
\end{equation}
For $r=1$, \eqref{e:mainr} coincides with \eqref{e:main1}. Moreover, for every fixed $d\ge2$ and $r\ge1$, the map $(r,\infty)\ni p\mapsto\gamma$ is nondecreasing, and $\gamma\to\frac1{dr}$ as $p\to\infty$.
\end{theorem}
\noindent The proof of Theorem~\ref{thm:mainr} is given in Section~\ref{sec:r}.

\begin{remark}[Suboptimality of $\gamma$ in Theorem~\ref{thm:mainr}]\label{rem:truncation}
In the sequel, we show that for $r>1$ and large $p$ the exponent $\gamma$ of Theorem~\ref{thm:mainr} is not optimal.
Let $d\ge2$, $1<r<\infty$ with $r\ne\frac{d+2}2$. Let $\alpha_r$ be given in \eqref{e:Zighem}, and fix $p>\frac r{\alpha_r}$. We set
\begin{equation*}
\widetilde\gamma:=\frac{\alpha_r p-r}{p-r}\in(0,\alpha_r).
\end{equation*}
By Lemma \ref{lem:truncado} there exists a constant $C>0$, depending only on $d$, $r$, and $p$, such that for all $\mu,\nu\in\mathcal P_p(\R^d)$, with $K=K_p(\mu,\nu)$ given in \eqref{e:Kdef},
\begin{equation*}
\mathcal W_r(\mu,\nu)\le C\,K^{1-\widetilde\gamma}\,\SW_r(\mu,\nu)^{\widetilde\gamma}.
\end{equation*}
\emph{Comparison with Theorem~\ref{thm:mainr}.} For every $r>1$ we have $\alpha_r>\frac1{dr}$ by \eqref{e:Zighem}, and hence
\begin{equation*}
\lim_{p\to\infty}\widetilde\gamma=\alpha_r>\frac1{dr}=\lim_{p\to\infty}\gamma,
\end{equation*}
where $\gamma$ is given in \eqref{e:mainr}. Therefore, $\widetilde\gamma>\gamma$ for all sufficiently large $p$, and the exponent $\gamma$ of Theorem~\ref{thm:mainr} is not optimal for such $p$. On the other hand, $\widetilde\gamma\to0$ as $p\downarrow\frac r{\alpha_r}$, while $\gamma$ stays bounded away from $0$, so that $\gamma>\widetilde\gamma$ for all $p>\frac r{\alpha_r}$ sufficiently close to $\frac r{\alpha_r}$.  For $r=1$, the same argument with $\alpha_1=\frac1d$ gives, for every $p>d$,
\begin{equation*}
\widetilde\gamma=\frac{p-d}{d(p-1)}<\frac1d,
\end{equation*}
so Theorem~\ref{thm:main1} gives the better exponent.
\end{remark}

\noindent In the case of bounded support, our method recovers the bound of \cite[Theorem~2.1]{D} with an explicit constant. An explicit lower bound for the optimal constant in \eqref{e:CFMW} is obtained in \cite{Nor26}.

\begin{theorem}\label{thm:compact}
Let $d\ge2$.
Then there exists a constant $C_d>0$ such that for every $R>0$ and all Borel probability measures $\mu,\nu$ on $\R^d$ supported in $B_R$
\begin{equation}\label{e:compact}
\mathcal W_1(\mu,\nu)\le C_d\,\cdot R^{\frac{d-1}d}\,\cdot\SW_1(\mu,\nu)^{\frac1d},
\end{equation}
where $C_d$ is given in \eqref{eq:Cd} and depends only on $d$ and, through $\Lambda$ and $A$, on the mollifier $\phi$ fixed in Subsection~\ref{sec:kernel}.
\end{theorem}
\noindent The proof of Theorem~\ref{thm:compact} is given in Section~\ref{sec:compact}.

In the sequel, we introduce three further distances. For every $d\ge1$ and all $\mu,\nu\in\mathcal P_1(\R^d)$ we define the quadratic sliced and the max-sliced Wasserstein distance of order one by
\begin{equation}\label{e:SW12def}
\SW_{1,2}(\mu,\nu):=\Big[\fint_{\Sph^{d-1}}\mathcal W_1\big(\mu^\theta,\nu^\theta\big)^2\dd\theta\Big]^{1/2},\qquad \mathcal{M}\SW_1(\mu,\nu):=\sup_{\theta\in\Sph^{d-1}}\mathcal W_1\big(\mu^\theta,\nu^\theta\big),
\end{equation}
and the Fourier-based distance
\begin{equation}\label{e:Ddef}
\mathcal D(\mu,\nu):=\sup_{t\in\R^d\setminus\{0\}}\frac{1}{|t|}\Big|\int_{\R^d}e^{i\langle t,x\rangle}\dd\mu(x)-\int_{\R^d}e^{i\langle t,x\rangle}\dd\nu(x)\Big|.
\end{equation}
The distance $\mathcal D$ is the Fourier-based metric of order one introduced in \cite{GTW95} in kinetic theory. Comparisons between Fourier-based metrics and Wasserstein distances are studied in \cite{ACGTV20,CT07}, see in particular \cite[Proposition~2.12 and Corollary~2.17]{CT07} and \cite[Proposition~4.4]{TM26} for the Fourier-based metric of order two and the Wasserstein distance of order two under moment assumptions.
By Proposition~\ref{prop:metric}, the map $\Sph^{d-1}\ni\theta\mapsto\mathcal W_1(\mu^\theta,\nu^\theta)$ is continuous, so both quantities in \eqref{e:SW12def} are finite, and $\mathcal D(\mu,\nu)\le\mathcal M\SW_1(\mu,\nu)<\infty$ by \eqref{e:onedimfourier}. Each of the three quantities in \eqref{e:SW12def} and \eqref{e:Ddef} is a metric on $\mathcal P_1(\R^d)$: for $\SW_{1,2}$ and $\mathcal M\SW_1$ this follows as in the proof of Proposition~\ref{prop:metric}, and for $\mathcal D$ from the uniqueness of the Fourier transform of finite measures. We fix the mollifier $\phi$ of Subsection~\ref{sec:kernel} and set, for every $d\ge1$ and every $p\in(1,\infty)$,
\begin{equation}\label{e:Edp}
\begin{gathered}
c_\phi:=\omega_d^{1/2}\,\|\phi\|_{L^2(\R^d)},\qquad D_*:=3\cdot2^{d/2}c_\phi,\qquad \varepsilon_*:=\frac{d(p-1)}{d+2},\\[1mm]
E_{d,p}:=\frac{d+2}{2}\Big(\frac2d\Big)^{\frac d{d+2}}D_*^{\frac2{d+2}}(6\Lambda)^{\frac d{d+2}}\Big[1+\frac{q\,4^{pd/(d+2)}}{2^{\varepsilon_*}-1}\Big],
\end{gathered}
\end{equation}
where $\omega_d$ is the volume of the unit ball of $\R^d$, see Subsection~\ref{sec:prelim}, $\Lambda$ is given in \eqref{e:Lambda}, and $q=\max\{1,\frac8{3\Lambda2^p}\}$ as in \eqref{eq:Fdp}.

\begin{theorem}[Fourier-based and max-sliced bounds]\label{thm:fourier}
Let $d\ge1$ and $p>1$. Then for all $\mu,\nu\in\mathcal P_p(\R^d)$ it follows that
\begin{equation}\label{e:fourierlower}
\begin{aligned}
\SW_1(\mu,\nu)\le\SW_{1,2}(\mu,\nu)&\le\mathcal{M}\SW_1(\mu,\nu)\le\mathcal W_1(\mu,\nu),\\
\mathcal D(\mu,\nu)&\le\mathcal{M}\SW_1(\mu,\nu).
\end{aligned}
\end{equation}
Moreover, for every $\mathcal{Q}\in\{\mathcal D,\SW_{1,2},\mathcal M\SW_1\}$ and all $\mu,\nu\in\mathcal P_p(\R^d)$ it follows that
\begin{equation}\label{e:fourierupper}
\mathcal W_1(\mu,\nu)\le E_{d,p}\cdot K^{\frac d{d+2}}\cdot \mathcal{Q}(\mu,\nu)^{\frac2{d+2}},
\end{equation}
where $K=K_p(\mu,\nu)$ is given in \eqref{e:Kdef} and $E_{d,p}$ is given in \eqref{e:Edp} and depends only on $d$, $p$, and, through $\Lambda$ and $\|\phi\|_{L^2(\R^d)}$, on the mollifier $\phi$ fixed in Subsection~\ref{sec:kernel}.
\end{theorem}
\noindent The proof of Theorem~\ref{thm:fourier} is given in Section~\ref{sec:fourier}.

\begin{remark}[Optimality and comparison]\label{rem:fourieropt}
\begin{itemize}~
\item[(a)] By \cite[Theorem~1.1]{NilesWeedShkrob2026}, for every $d\ge2$, if there exist $C>0$ and $\vartheta>0$ such that
\begin{equation*}
\mathcal W_1(\mu,\nu)\le C\,\mathcal M\SW_1(\mu,\nu)^{\vartheta}
\end{equation*}
for all probability measures $\mu,\nu$ supported in the unit ball, then $\vartheta\le\frac2{d+2}$. Such measures have all moments bounded by $1$, and \[\mathcal D(\mu,\nu)\le\mathcal M\SW_1(\mu,\nu)
\quad \textrm{ and }\quad
\SW_{1,2}(\mu,\nu)\le\mathcal M\SW_1(\mu,\nu)\] for all $\mu,\nu\in\mathcal P_p(\R^d)$ by \eqref{e:fourierlower}. Hence, for every $d\ge2$ and every $p>1$, the exponent $\frac2{d+2}$ in \eqref{e:fourierupper} cannot be improved for any of the three choices of $\mathcal{Q}$.
\item[(b)] The exponent $\frac2{d+2}$ does not depend on $p$, while the corresponding exponent $\frac2{d\,p/(p-1)+2}$ of \cite[Theorem~1.1]{BG24} tends to $\frac2{d+2}$ only as $p\to\infty$. As in Theorem~\ref{thm:main1}, the gain comes from mollifying each dyadic shell at its own scale.
\item[(c)] Since $\SW_1(\mu,\nu)\le\SW_{1,2}(\mu,\nu)$ for all $\mu,\nu\in\mathcal P_1(\R^d)$, Theorem~\ref{thm:main1} gives for every $d\ge2$, every $p>1$, and all $\mu,\nu\in\mathcal P_p(\R^d)$
\begin{equation*}
\mathcal W_1(\mu,\nu)\le F_{d,p}K^{\frac{d-1}d}\SW_{1,2}(\mu,\nu)^{\frac1d}.
\end{equation*}
For every $d\ge3$ we have
\begin{equation*}
\frac2{d+2}-\frac1d=\frac{d-2}{d(d+2)}>0,
\end{equation*}
and for $d=2$ both exponents equal $\frac12$. Hence, in terms of $\SW_{1,2}$, Theorem~\ref{thm:fourier} improves Theorem~\ref{thm:main1} for every $d\ge3$. For $d=2$, item~(a) and the inequality $\SW_1(\mu,\nu)\le\mathcal M\SW_1(\mu,\nu)$ from \eqref{e:fourierlower} show that the exponent $\frac1d$ in \eqref{e:main1} cannot be improved.
\item[(d)] For every fixed $d\ge1$ we have
\begin{equation*}
\limsup_{p\downarrow1}\,(p-1)E_{d,p}<\infty,\qquad\mbox{ since }\quad\lim_{p\downarrow1}\frac{2^{\varepsilon_*}-1}{\varepsilon_*\ln2}=1.
\end{equation*}

\item[(e)] Lemma~\ref{lem:W1Wr} and \eqref{e:fourierupper} yield for every $d\ge1$, all $1\le r<p<\infty$, every $\mathcal{Q}\in\{\mathcal D,\SW_{1,2},\mathcal M\SW_1\}$, and all $\mu,\nu\in\mathcal P_p(\R^d)$, with $\tau=\frac{p-r}{p-1}$,
\begin{equation*}
\mathcal W_r(\mu,\nu)\le2^{\frac{p(1-\tau)}r}E_{d,p}^{\frac\tau r}\,K^{1-\frac{2\tau}{(d+2)r}}\,\mathcal{Q}(\mu,\nu)^{\frac{2\tau}{(d+2)r}}.
\end{equation*}
\end{itemize}
\end{remark}

\begin{table}[H]
\centering\footnotesize
\renewcommand{\arraystretch}{1.1}
\setlength{\tabcolsep}{4pt}
\begin{tabular}{|>{\raggedright\arraybackslash}p{2.8cm}|>{\raggedright\arraybackslash}p{7.8cm}|>{\raggedright\arraybackslash}p{4.0cm}|}
\hline
Source & Result & Setting\\\hline
\cite[\S5.1]{Bonnotte} & $\SW_p(\mu,\nu)\le \kappa_{d,p}^{1/p}\,\mathcal W_p(\mu,\nu)\le \mathcal W_p(\mu,\nu)$ (Proposition~\ref{prop:upper}) & $\mu,\nu\in\mathcal P_p(\R^d)$, $p\ge1$\\\hline
\cite[Lemma~5.1.4]{Bonnotte} & $\mathcal W_1(\mu,\nu)\le C(d)\,R^{\frac d{d+1}}\,\SW_1(\mu,\nu)^{\frac1{d+1}}$ & $r=1$, supports in $B_R$\\\hline
\cite[Theorem~5.1.5]{Bonnotte} & $\mathcal W_p(\mu,\nu)^p\le C_{d,p}\,R^{\,p-\frac1{d+1}}\,\SW_p(\mu,\nu)^{\frac1{d+1}}$ & $r=p\ge1$, supports in $B_R$\\\hline
\cite[Thm.~1.1]{BG24} & $\mathcal W_1(\mu,\nu)\le18\,b^{1-\alpha}\,\mathcal M\SW_1(\mu,\nu)^{\alpha}$, $\alpha=\frac2{d\,p/(p-1)+2}$ (where $\mathcal M\SW_1(\mu,\nu)\ge\SW_1(\mu,\nu)$, see \eqref{e:fourierlower}) & $r=1$, $d\ge1$, $\mom_p(\mu),\mom_p(\nu)\le b^p$, $p>1$\\\hline
\cite[(1.6)]{BG24} & $\mathcal W_1(\mu,\nu)\le18\,\mathcal M\SW_1(\mu,\nu)^{\frac2{d+2}}$ & $r=1$, $d\ge1$, supports in $B_1$\\\hline
\cite[Thm.~2.1]{D} & $\mathcal W_1(\mu,\nu)\le c_d\,R^{\frac{d-1}d}\,\SW_1(\mu,\nu)^{\frac1d}$, exponent $\frac1d$ optimal for every $d\ge3$ & $r=1$, $d\ge2$, supports in $B_R$\\\hline
\cite[Cor.~2.2]{D} & $\mathcal W_1(\mu,\nu)\le\SW_1(\mu,\nu)+2^{\frac1d}c_d\,\SW_1(\mu,\nu)^{\frac1d}L_\alpha(\mu,\nu)^{\frac{d-1}d}$, where $L_\alpha(\mu,\nu)=\frac1\alpha\log\frac{M_\alpha(\mu,\nu)}{\SW_1(\mu,\nu)}$, $M_\alpha(\mu,\nu)=\int_{\R^d}|x|e^{\alpha|x|}\dd(\mu+\nu)(x)$, and $c_d$ is the constant of \cite[Thm.~2.1]{D} & $r=1$, odd $d\ge3$, $M_\alpha(\mu,\nu)<\infty$ for some $\alpha>0$\\\hline
\cite{KT} & A one-parameter family of sliced metrics, containing $\SW_p$ and the max-sliced $\mathcal W_p$, is complete, separable, has a dual representation and is topologically equivalent to $\mathcal W_p$, in general not bi-Lipschitz equivalent to $\mathcal W_p$, and not geodesic unless $p=1$ or $d=1$. No H\"older rate. & $1\le p<\infty$, $\mu,\nu\in\mathcal P_p(\R^d)$\\\hline
\cite{BayGuo} & $\SW_p$ and the max-sliced $\mathcal W_p$ induce the same convergence as $\mathcal W_p$, and for $d\ge2$ $\SW_1$ is not strongly (bi-Lipschitz) equivalent to $\mathcal W_1$. The claimed strong equivalence of $\mathcal W_1$ and max-sliced $\mathcal W_1$ does not hold for $d\ge2$, see the erratum \cite{BayGuoErr}. & $p\ge1$, $\mu,\nu\in\mathcal P_p(\R^d)$\\\hline
\cite[Thms.~1.8, 3.1]{LM} & $\mathcal W_r(\mu,\nu)\le C\,\SW_r(\mu,\nu)^{\beta}$, $\beta=\frac{p-r}{r(dp-1)}$ for odd $d$, $\beta=\frac{p-r}{r((d+1)p-1)}$ for even $d$ & $1\le r<p$, $d\ge2$, $\mom_p(\mu),\mom_p(\nu)\le R^p$\\\hline
\cite[Thm.~1.1]{Zighem} & $\mathcal W_r(\mu,\nu)\le C\,\SW_r(\mu,\nu)^{\alpha_r}$ if $r\ne\frac{d+2}2$, with the optimal exponent $\alpha_r$ in \eqref{e:Zighem}. In particular, $\alpha_1=\frac1d$ & $r\ge1$, $d\ge2$, supports in $B_1$\\\hline
\cite[Thm.~1.1, Rem.~3.6]{Zighem} & $\mathcal W_r(\mu,\nu)\le C\,\mathcal M\SW_r(\mu,\nu)^{\beta_r}$ if $r\ne\frac{d+2}2$, with the optimal exponent $\beta_r=\frac2{d+2}$ for $1\le r<\frac{d+2}2$ and $\beta_r=\frac1r$ for $r\ge\frac{d+2}2$. In particular, $\mathcal W_1(\mu,\nu)\le C\,\SW_{1,2}(\mu,\nu)^{\frac2{d+2}}$ with an optimal exponent & $r\ge1$, $d\ge2$, supports in $B_1$\\\hline
\cite[Thm.~5.2]{TM26} & $\mathcal W_2(\mu,\nu)\le C\,\mathcal M\SW_2(\mu,\nu)^{q}$ for some $q\in(0,\frac12]$, where $C$ and $q$ depend only on $d$, $\rho$, and the moment bound and are not explicit & $r=2$, $d\ge1$, centered $\mu,\nu$ with bounded absolute moments of order $2+\rho$, $\rho>0$\\\hline
Theorem~\ref{thm:main1} & $\mathcal W_1(\mu,\nu)\le F_{d,p}\,K^{\frac{d-1}d}\,\SW_1(\mu,\nu)^{\frac1d}$ & $r=1$, $d\ge2$, $\mu,\nu\in\mathcal P_p(\R^d)$, $p>1$\\\hline
Theorem~\ref{thm:mainr} & $\mathcal W_r(\mu,\nu)\le H_{d,r,p}\,K^{1-\gamma}\,\SW_r(\mu,\nu)^{\gamma}$, $\gamma=\frac{p-r}{dr(p-1)}$ & $1\le r<p$, $d\ge2$, $\mu,\nu\in\mathcal P_p(\R^d)$\\\hline
Remark~\ref{rem:truncation} & $\mathcal W_r(\mu,\nu)\le C\,K^{1-\widetilde\gamma}\,\SW_r(\mu,\nu)^{\widetilde\gamma}$, $\widetilde\gamma=\frac{\alpha_r p-r}{p-r}$, larger than $\gamma$ of Theorem~\ref{thm:mainr} for all sufficiently large $p$ & $1<r$, $r\ne\frac{d+2}2$, $p>\frac r{\alpha_r}$, $d\ge2$, $\mu,\nu\in\mathcal P_p(\R^d)$\\\hline
Theorem~\ref{thm:compact} & $\mathcal W_1(\mu,\nu)\le C_d\,R^{\frac{d-1}d}\,\SW_1(\mu,\nu)^{\frac1d}$ (as in \cite{D}, explicit $C_d$) & $r=1$, $d\ge2$, supports in $B_R$\\\hline
\cite[Thm.~1.1]{NilesWeedShkrob2026} & The exponent $\frac2{d+2}$ for the max-sliced distance cannot be improved & $r=1$, $d\ge2$, supports in $B_1$\\\hline
 Theorem~\ref{thm:fourier} & $\mathcal W_1(\mu,\nu)\le E_{d,p}\,K^{\frac d{d+2}}\,\mathcal{Q}(\mu,\nu)^{\frac2{d+2}}$, $\mathcal{Q}\in\{\mathcal D,\SW_{1,2},\mathcal M\SW_1\}$, exponent optimal for every $d\ge2$ & $r=1$, $d\ge1$, $\mu,\nu\in\mathcal P_p(\R^d)$, $p>1$\\\hline
\end{tabular}
\caption[Comparisons of $\mathcal W_r$ with sliced, max-sliced, and Fourier-based distances]{Comparisons of $\mathcal W_r$ with sliced, max-sliced, and Fourier-based distances. In each row, $C(d)$, $C_{d,p}$, $c_d$, and $C$ denote positive constants that do not depend on $\mu$ and $\nu$. For every $r\ge1$ and all $\mu,\nu\in\mathcal P_r(\R^d)$ we write $\mathcal M\SW_r(\mu,\nu):=\sup_{\theta\in\Sph^{d-1}}\mathcal W_r(\mu^\theta,\nu^\theta)$, which coincides for $r=1$ with \eqref{e:SW12def}.}\label{tab:lit}
\end{table}

\subsection{Strategy of the proof and plan of the paper}\label{ss:strategy}
In Subsection~\ref{sec:prelim}, we fix the notation and recall the Kantorovich--Rubinstein duality \eqref{eq:KR} and the Fourier slice identity \eqref{eq:slice}. Throughout Subsection~\ref{ss:strategy}, we fix $d\ge2$, $p>1$, and $\mu,\nu\in\mathcal P_p(\R^d)$ with $K=K_p(\mu,\nu)>0$ and $\SW_1(\mu,\nu)>0$, and we let $\psi:\R^d\to\R$ be an arbitrary $1$-Lipschitz function with $\psi(0)=0$. For two positive quantities $a$ and $b$ we write $a\simeq b$ if there exists a constant $c\ge1$, depending only on $d$, $p$, $\Lambda$, and $A$, such that $c^{-1}b\le a\le c\,b$.

In Subsection~\ref{sec:kernel}, for every $\lambda>0$ we replace $\mu$ and $\nu$ by the laws $\mu_\lambda$ and $\nu_\lambda$ of $X+\lambda Z$ and $Y+\lambda Z$, respectively, where $X\sim\mu$, $Y\sim\nu$, that is, $X$ and $Y$ are random vectors with laws $\mu$ and $\nu$, and $Z$ is independent of $X$ and $Y$ with a smooth density $\phi$ supported in $B_1$. For every $\lambda>0$ this costs at most $\Lambda\lambda$ in $\mathcal W_1$ for each measure, where $\Lambda=\mathbb E[|Z|]$ and $\mathbb E$ denotes the expectation. Lemma~\ref{lem:kernel} shows that for every $\lambda>0$ the filter kernel $\mathbf k_\lambda$ with Fourier symbol $s\mapsto|s|^{d-1}\widehat\phi(\lambda s)$, where $\widehat\phi$ denotes the Fourier transform of $\phi$, written as a function on $\R$ as in Subsection~\ref{sec:kernel}, belongs to $L^1(\R)$ with
\begin{equation*}
\|\mathbf k_\lambda\|_{L^1}=\lambda^{-(d-1)}A.
\end{equation*}

In Section~\ref{sec:key}, we establish the key estimate, Proposition~\ref{prop:key}: for all $\lambda,\rho,M>0$ and every Lipschitz function $h:\R^d\to\R$ with $\supp h\subseteq B_\rho$ and $|\nabla h(x)|\le M$ for a.e.\ $x\in\R^d$, it follows that
\begin{equation}\label{e:strat-key}
\int_{\R^d}h\dd(\mu_\lambda-\nu_\lambda)\le c_A\,M\Big(\frac\rho\lambda\Big)^{d-1}\SW_1(\mu,\nu),
\end{equation}
where $c_A$ is given in \eqref{e:A}.
By \eqref{eq:slice}, the left-hand side of \eqref{e:strat-key} is $\frac{d\,\omega_d}2$ times the average over all $\theta\in\Sph^{d-1}$ of the pairings of $\mu^\theta-\nu^\theta$ with $G_\theta=u_\theta*\mathbf k_\lambda$, where $u_\theta$ is the Radon transform of $h$ in the direction $\theta$, see \cite{Helgason,Natterer}.  Since $\mathbf k_\lambda\in L^1(\R)$, for every $\theta\in\Sph^{d-1}$ we have
\begin{equation*}
\Lip(G_\theta)\le\|\mathbf k_\lambda\|_{L^1}\Lip(u_\theta),
\end{equation*}
where $\Lip(f)$ denotes the Lipschitz constant of a Lipschitz function $f$,
and, for every $\theta\in\Sph^{d-1}$, \eqref{e:KRlip} on $\R$ bounds the corresponding pairing from above by $\Lip(G_\theta)\,\mathcal W_1(\mu^\theta,\nu^\theta)$.

In Section~\ref{sec:proof1}, we prove Theorem~\ref{thm:main1}. Since \eqref{e:strat-key} requires a compactly supported test function, we decompose
\begin{equation*}
\psi(y)=\sum_{j\ge0}h_j(y)\quad\mbox{ for all } y\in\R^d,\qquad\mbox{ where }\quad \rho_j:=2^jK\quad\mbox{ for every } j\ge0,
\end{equation*}
the series converges pointwise on $\R^d$, for every $j\ge0$ the function $h_j$ is $3$-Lipschitz, $\supp h_0\subseteq B_{2\rho_0}$, and for every $j\ge1$ the function $h_j$ is supported in the dyadic shell
\begin{equation*}
\{y\in\R^d:\rho_j/2\le|y|\le2\rho_j\}.
\end{equation*}
Each shell is mollified at its own scale $\lambda$. By \eqref{e:strat-key} and Markov's inequality, there exist $a_j,b_j>0$ for every $j\ge0$, given in \eqref{e:ajbj}, with
\begin{equation*}
a_j\simeq\rho_j^{d-1}\SW_1(\mu,\nu)\qquad\mbox{ and }\qquad b_j\simeq K^p\rho_j^{-p}\qquad\mbox{ for every } j\ge0,
\end{equation*}
such that
\begin{equation}\label{e:strat-shell}
\int_{\R^d}h_j\dd(\mu-\nu)\le a_j\lambda^{-(d-1)}+b_j\lambda
\end{equation}
for every $\lambda>0$ if $j=0$, and for every $\lambda\in(0,\rho_j/4]$ if $j\ge1$. Optimizing \eqref{e:strat-shell} in $\lambda$ separately for each $j\ge0$, and using the trivial bound \eqref{e:trivialbound} when the optimal $\lambda$ exceeds $\rho_j/4$, we obtain for every $j\ge0$ a bound of order
\begin{equation}\label{e:strat-sum}
a_j^{\frac1d}b_j^{\frac{d-1}d}\simeq K^{\frac{d-1}d}\,\SW_1(\mu,\nu)^{\frac1d}\,2^{-j\varepsilon},\qquad\mbox{ where }\quad \varepsilon=\frac{(d-1)(p-1)}d.
\end{equation}
Since $d\ge2$ and $p>1$, we have $\varepsilon>0$, and hence the series over $j\ge0$ of the right-hand side of \eqref{e:strat-sum} converges. For $p=1$ we have $\varepsilon=0$ and this series diverges. The resulting bound does not depend on $\psi$, and taking the supremum over all $1$-Lipschitz functions $\psi$ with $\psi(0)=0$ in \eqref{eq:KR} yields \eqref{e:main1}. A single truncation radius gives an exponent strictly smaller than $\frac1d$, see Remark~\ref{rem:single} in Section~\ref{sec:compact}.

In Section~\ref{sec:compact}, we prove Theorem~\ref{thm:compact}: for every $R>0$ and all probability measures $\mu,\nu$ supported in $B_R$, a single cutoff at a radius of order $R$ suffices, see Lemma~\ref{lem:master}. In Section~\ref{sec:r}, we deduce Theorem~\ref{thm:mainr} for all $1\le r<p$ from Theorem~\ref{thm:main1} by the interpolation inequalities of Lemma~\ref{lem:W1Wr}. In Section~\ref{sec:fourier}, we prove Theorem~\ref{thm:fourier}: the key estimate \eqref{e:strat-key} is replaced by a Fourier estimate with the factor $(\rho/\lambda)^{d/2}$, see Proposition~\ref{prop:keyfourier}, and the dyadic decomposition of Section~\ref{sec:proof1} is applied verbatim. In Appendix~\ref{sec:basic}, we verify that for every $p\ge1$ the map $\SW_p$ is a metric on $\mathcal P_p(\R^d)$ and that for all $\mu,\nu\in\mathcal P_p(\R^d)$
\begin{equation*}
\SW_p(\mu,\nu)\le\mathcal W_p(\mu,\nu),
\end{equation*}
see Propositions~\ref{prop:metric} and~\ref{prop:upper}.

\section{Preliminaries}

\subsection{Notation and standard results}\label{sec:prelim}
In Subsection~\ref{sec:prelim} we introduce the standard notation of this manuscript.
For every $d\ge1$ and every $\rho>0$, we denote by $B_\rho$ the closed ball of radius $\rho$ centered at $0$ in $\mathbb{R}^{d}$, equipped with the Euclidean inner product $\langle\cdot,\cdot\rangle$, and by
\begin{equation*}
\omega_{d}=\frac{\pi^{d/2}}{\Gamma(\frac{d}2+1)},\qquad \omega_0=1,
\end{equation*}
the volume of the unit ball of $\R^{d}$. The unit sphere $\Sph^{d-1}$ is equipped with the surface measure $\dd\theta$ with total mass $d\,\omega_{d}$. For $d=1$, we have $\Sph^0=\{-1,1\}$ and $\dd\theta$ is the counting measure. For every integrable function $f:\Sph^{d-1}\to\R$ we write
\begin{equation*}
\fint_{\Sph^{d-1}}f(\theta)\dd\theta:=\frac1{d\,\omega_{d}}\int_{\Sph^{d-1}}f(\theta)\dd\theta .
\end{equation*}
We write  $e_1=(1,0,\dots,0)\in\R^{d}$ for the first canonical basis vector, and, for every $\theta\in\Sph^{d-1}$, $\theta^\perp:=\{y\in\R^{d}:\langle\theta,y\rangle=0\}$, endowed with the $(d-1)$-dimensional Lebesgue measure $\dd y$.
For all Borel probability measures $\mu,\nu$ on $\R^{d}$, let $\Cpl(\mu,\nu)$ be the set of couplings of $\mu$ and $\nu$, that is, the set of Borel probability measures on $\R^{d}\times\R^{d}$ with marginals $\mu$ and $\nu$. Then for every $p\geq 1$ and all $\mu,\nu\in\mathcal P_p(\R^{d})$
\begin{equation}\label{e:Wp}
\mathcal W_p(\mu,\nu)=\inf_{\pi\in\Cpl(\mu,\nu)}\Big(\int_{\R^{d}\times\R^{d}}|x-y|^p\dd\pi(x,y)\Big)^{1/p},
\end{equation}
and an optimal coupling in \eqref{e:Wp} exists for all $\mu,\nu\in\mathcal P_p(\R^{d})$.

\paragraph{Duality.} For all $d\ge1$ and all $\mu,\nu\in\mathcal P_1(\R^{d})$ we have the Kantorovich--Rubinstein duality, see \cite{Santambrogio,Villani2009},
\begin{equation}\label{eq:KR}
\mathcal W_1(\mu,\nu)=\sup\Big\{\int_{\R^{d}}\psi\dd(\mu-\nu):\ \psi:\R^{d}\to\R\ \text{is $1$-Lipschitz}\Big\}.
\end{equation}
As a consequence,
\begin{equation}\label{e:KRlip}
\Big|\int_{\R^{d}} f\dd(\mu-\nu)\Big|\le\Lip(f)\,\mathcal W_1(\mu,\nu)
\end{equation}
 for all $\mu,\nu\in\mathcal P_1(\R^{d})$ and every Lipschitz function $f:\R^{d}\to\R$ with Lipschitz constant $\Lip(f)$. Without loss of generality, the supremum in \eqref{eq:KR} can be taken over all $1$-Lipschitz functions $\psi$ with $\psi(0)=0$. Note that every such $\psi$ satisfies $|\psi(y)|\le|y|$ for all $y\in\R^{d}$.
All statements of Subsection~\ref{sec:prelim} hold for every $d\ge1$. We apply them in $\R^d$ and, for the projected measures $\mu^\theta$ and $\nu^\theta$, on $\R$, that is, with $d=1$.

\paragraph{Fourier transform.} For every $d\ge1$, every $f\in L^1(\R^{d})$, and every finite Borel measure $\mu$ on $\R^{d}$ recall the Fourier transform of $f$ and $\mu$, given for every $\xi\in\R^{d}$ by
\begin{equation*}
\widehat f(\xi)=\int_{\R^{d}} e^{-2\pi i\langle\xi,x\rangle}f(x)\dd x,\qquad \widehat\mu(\xi)=\int_{\R^{d}} e^{-2\pi i\langle\xi,x\rangle}\dd\mu(x).
\end{equation*}
Throughout this manuscript, we use the Plancherel identity, the Fourier inversion theorem, and the following \emph{Fourier slice identity}: for every $d\ge1$, every finite Borel measure $\mu$ on $\R^d$, with $\mu^\theta=(\theta^*)_\#\mu$ as in \eqref{e:push}, all $\theta\in\Sph^{d-1}$, and all $s\in\R$,
\begin{equation}\label{eq:slice}
\widehat{\mu^\theta}(s)=\widehat\mu(s\theta),
\end{equation}
due to
\begin{equation*}
\int_\R e^{-2\pi ist}\dd\mu^\theta(t)=\int_{\R^d} e^{-2\pi is\langle\theta,x\rangle}\dd\mu(x).
\end{equation*}

\subsection{The mollifier and a kernel estimate}\label{sec:kernel}

In Subsection~\ref{sec:kernel}, we fix a mollifier $\phi$,
and assume $X\sim \mu$. We carry out the mollification of $\mu$ by $\phi$ as the law of $X+\lambda Z$ with independent $Z\sim \phi(x)\dd x$, for short $Z\sim\phi$, and a positive constant $\lambda$.
Then we estimate the $L^1$-norm of the associated Fourier kernel $\mathbf{k}$ given in \eqref{e:mk}. The scale $\lambda$ is chosen locally in Section~\ref{sec:proof1}.

For every $d\ge1$ we fix a radial function $\phi\in C_c^\infty(\R^{d})$ with $\phi(x)\ge0$ for all $x\in\R^{d}$, $\supp\phi\subseteq B_1$, and $\int_{\R^{d}}\phi(x)\dd x=1$. Note that $\phi$ is fixed for each $d$ (for instance, a normalized standard bump). For every $\lambda>0$ and every $\mu\in\mathcal P_1(\R^{d})$ we set
\begin{equation}\label{e:philambda}
\phi_\lambda(x):=\lambda^{-d}\phi(x/\lambda)\quad\mbox{ for all }x\in\R^{d},\qquad \mu_\lambda:=\phi_\lambda*\mu .
\end{equation}
The measure $\mu_\lambda$ is the law of $X+\lambda Z$, where $X\sim\mu$ and $Z\sim\phi$ are independent. Note that the random vector $X+\lambda Z$ has a bounded continuous density. Moreover, $\mu_\lambda\in\mathcal P_1(\R^{d})$, since
\begin{equation*}
\mathbb E[|X+\lambda Z|]\le\mathbb E[|X|]+\lambda.
\end{equation*}
 We denote the first absolute moment of $Z$ by
\begin{equation}\label{e:Lambda}
\Lambda:=\int_{\R^{d}}|z|\,\phi(z)\dd z\in(0,1].
\end{equation}
Since $\phi$ is real-valued and rotationally invariant, its Fourier transform $\widehat\phi$ is real-valued, rotationally invariant, even, and a Schwartz function. Therefore, we may write $\widehat\phi(s):=\widehat\phi(se_1)$ for every $s\in\R$, so that
\begin{equation*}
\widehat\phi(s\theta)=\widehat\phi(s)\quad\mbox{ for all } s\in\R,\ \theta\in\Sph^{d-1},\qquad \widehat{\phi_\lambda}(\xi)=\widehat\phi(\lambda\xi)\quad\mbox{ for all } \lambda>0,\ \xi\in\R^{d}.
\end{equation*}
 For all $s,t\in\R$ we define
\begin{equation}\label{e:mk}
\mathbf{m}(s):=|s|^{d-1}\widehat\phi(s),\qquad \mathbf{k}(t):=\int_\R \mathbf{m}(s)e^{2\pi ist}\dd s,
\end{equation}
\begin{equation}\label{e:A}
A:=\|\mathbf{k}\|_{L^1(\R)},\qquad c_A:=\tfrac12\,d\,\omega_{d}\,\omega_{d-1}\,A .
\end{equation}
We point out that all constants in Sections~\ref{sec:key}--\ref{sec:compact} depend on $\phi$ only through $\Lambda$ and $A$. The bound \eqref{e:unperturbed} of Lemma~\ref{lem:kernel} follows from the Cauchy--Schwarz inequality and the Plancherel theorem. The same argument for a kernel of this type is used in the proof of \cite[Lemma~3.4]{Zighem}.

\begin{lemma}\label{lem:kernel}
Let $d\ge2$. In the setting of \eqref{e:philambda}--\eqref{e:A}, it follows that
\begin{equation}\label{e:unperturbed}
A\le\sqrt\pi\,\sqrt{\|\mathbf{m}\|_{L^2}^2+(2\pi)^{-2}\|\mathbf{m}'\|_{L^2}^2}<\infty.
\end{equation}
Moreover, for every $\lambda>0$ the function
\begin{equation*}
\mathbf{k}_\lambda(t):=\lambda^{-d}\mathbf{k}(t/\lambda)\qquad\mbox{for all }t\in\R,
\end{equation*}
satisfies
\begin{equation}\label{e:scaledmollifier}
\|\mathbf{k}_\lambda\|_{L^1}=\lambda^{-(d-1)}A,\qquad\widehat{\mathbf{k}_\lambda}(s)=|s|^{d-1}\widehat\phi(\lambda s)\quad\text{for all } s\in\R.
\end{equation}
\end{lemma}
\begin{proof}
Since the function $s\mapsto|s|^{d-1}$ is locally Lipschitz for $d\ge2$, the function ${\mathbf m}$ is locally absolutely continuous with
\begin{equation*}
\mathbf{m}'(s)=(d-1)|s|^{d-2}\operatorname{sgn}(s)\widehat\phi(s)+|s|^{d-1}\widehat\phi'(s)\qquad\text{for a.e. } s\in\R.
\end{equation*}
By the rapid decay of $\widehat\phi$, both $\mathbf{m}$ and $\mathbf{m}'$ belong to $L^1\cap L^2$. Hence $\mathbf{k}$ is bounded and continuous, and the Plancherel theorem yields
\begin{equation}\label{e:planck}
\|\mathbf{k}\|_{L^2}=\|\mathbf{m}\|_{L^2}.
\end{equation}
By the Cauchy--Schwarz inequality we have
\begin{equation}\label{e:CS}
\int_\R|\mathbf{k}(t)|\dd t \le\Big(\int_\R\frac{\dd t}{1+t^2}\Big)^{1/2}\cdot \Big(\int_\R(1+t^2)|\mathbf{k}(t)|^2\dd t\Big)^{1/2}=\sqrt\pi\big(\|\mathbf{k}\|_{L^2}^2+\|t\mathbf{k}\|_{L^2}^2\big)^{1/2},
\end{equation}
where in a standard abuse of notation we denote by $t\mathbf{k}$ the function $t\mapsto t \mathbf{k}(t)$.
Finally, integration by parts and using  that the boundary terms vanish since $\mathbf m(s)\to0$ as $|s|\to\infty$
give
\begin{equation*}
\int_\R \mathbf{m}'(s)e^{2\pi ist}\dd s=-2\pi it\,\mathbf{k}(t)\qquad\mbox{for all }t\in\R,
\end{equation*}
so the Plancherel theorem yields
\begin{equation}\label{e:plancktk}
\|2\pi t\mathbf{k}\|_{L^2}=\|\mathbf{m}'\|_{L^2}.
\end{equation}
Inserting \eqref{e:planck} and \eqref{e:plancktk} in \eqref{e:CS} we obtain \eqref{e:unperturbed}.

We continue with \eqref{e:scaledmollifier}. By scaling, for every $\lambda>0$ we have
\begin{equation*}
\int_\R |\mathbf{k}_\lambda(t)|\dd t=\lambda^{-d}\int_\R|\mathbf{k}(t/\lambda)|\dd t=\lambda^{-d}\lambda A .
\end{equation*} Since $\mathbf m\in L^1$ is continuous, $\mathbf k$ is its inverse Fourier transform, and $\mathbf k\in L^1$ by \eqref{e:unperturbed}, the Fourier inversion theorem gives $\widehat{\mathbf k}(s)=\mathbf m(s)$ for a.e.\ $s\in\R$, hence for all $s\in\R$ since both sides are continuous. Consequently, for all $\lambda>0$ and $s\in\R$,
\begin{equation*}
\widehat{\mathbf{k}_\lambda}(s)=\lambda^{-d}\lambda\,\widehat{ \mathbf{k}}(\lambda s)=\lambda^{-(d-1)}\mathbf{m}(\lambda s)=|s|^{d-1}\widehat\phi(\lambda s).
\end{equation*}
\end{proof}

\section{The key estimate}\label{sec:key}

In Section~\ref{sec:key}, we establish the key estimate of this manuscript. In Section~\ref{sec:proof1} it is applied to each dyadic shell separately. It links the duality \eqref{eq:KR} with the sliced Wasserstein distance by disintegrating along the direction $\theta$ and integrating over the orthogonal hyperplanes. The strategy of Proposition~\ref{prop:key}, that is, the mollification of the test function, the representation of the mollified function by one-dimensional profiles through the inverse Radon transform, and a bound on the Lipschitz constants of these profiles, is the one of the proof of \cite[Theorem~2.1]{D} in \cite[Sections~2.3 and~2.4]{D}, see also \cite[Lemma~5.1.4]{Bonnotte} for an earlier bound with the exponent $\frac1{d+1}$. For odd $d$, an estimate of the form \eqref{eq:key} is contained in the proof of \cite[Lemma~3.2]{LM}. For even $d$, the proof in \cite{D} requires an additional estimate for the Hilbert transform, and in \cite{LM} the case of even $d$ is reduced to the dimension $d+1$. In Proposition~\ref{prop:key}, all dimensions $d\ge2$ are treated simultaneously by the $L^1$ bound of Lemma~\ref{lem:kernel}, and the constant $c_A$ is explicit.

\begin{proposition}\label{prop:key}
Let $d\ge2$ and $\lambda,\rho,M>0$, and let $h:\R^d\to\R$ be Lipschitz continuous with $\supp h\subseteq B_\rho$ and $|\nabla h(x)|\le M$ for a.e.\ $x\in\R^d$. Then for all $\mu,\nu\in\mathcal P_1(\R^d)$ it follows that
\begin{equation}\label{eq:key}
\int_{\R^d} h\dd(\mu_\lambda-\nu_\lambda)\le c_A\,M\,\rho^{d-1}\lambda^{-(d-1)}\,\SW_1(\mu,\nu),
\end{equation}
where $c_A$ is given in \eqref{e:A}.
\end{proposition}
\begin{proof} For short, we write $S=\SW_1(\mu,\nu)$. We divide the proof into four steps.

\noindent\emph{Step 1:} For every $\theta\in\Sph^{d-1}$ let
\begin{equation*}
u_\theta(t):=\int_{\theta^\perp}h(y+t\theta)\dd y\qquad\mbox{for all }t\in\R.
\end{equation*}
Note that for every $\theta\in\Sph^{d-1}$ the function $u_\theta$ is bounded with support in $[-\rho,\rho]$. Writing $x=y+t\theta$ in the Fourier integral we obtain, for all $\theta\in\Sph^{d-1}$ and $s\in\R$,
\begin{equation}\label{e:radonfourier}
\widehat h(s\theta)= \int_{\R^d} e^{-2\pi i s\langle \theta, x\rangle}h(x)\dd x =\int_\R e^{-2\pi ist}u_\theta(t)\dd t=\widehat{u_\theta}(s).
\end{equation}
In the sequel, we show that for every $\theta\in\Sph^{d-1}$ the function $u_\theta$ is Lipschitz continuous with Lipschitz constant $M\,\omega_{d-1}\,\rho^{d-1}$.
By Rademacher's theorem and Fubini's theorem, for a.e.\ $y\in\theta^\perp$ the function $v\mapsto h(y+v\theta)$ is Lipschitz with derivative $\langle\nabla h,\theta\rangle(y+v\theta)$ for a.e.\ $v\in\R$. Hence, for all $t_1,t_2\in\R$ with $t_1<t_2$,
\begin{equation}\label{e:uLip}
|u_\theta(t_2)-u_\theta(t_1)|\le\int_{t_1}^{t_2}\int_{\theta^\perp}|\langle\nabla h,\theta\rangle(y+v\theta)|\dd y\dd v\le(t_2-t_1)\,M\,\omega_{d-1}\rho^{d-1},
\end{equation}
because $\nabla h$ vanishes a.e. outside $B_\rho$, and the $(d-1)$-dimensional volume of the intersection of
$B_\rho \subseteq \R^d$ with the affine hyperplane $\theta^\perp+v\theta$ is at most the volume $\omega_{d-1}\rho^{d-1}$ of the $(d-1)$-dimensional ball with radius $\rho$.

\noindent\emph{Step 2: } Since $h$ is measurable and bounded with compact support, we have $h\in L^1\cap L^2$. The measure $\mu_\lambda-\nu_\lambda$ has the real Lebesgue density
\begin{equation}\label{e:g}
g=\phi_\lambda*(\mu-\nu)\in L^1\cap L^\infty,\qquad \widehat g(\xi)=\widehat\phi(\lambda\xi)\,[\widehat\mu(\xi)-\widehat\nu(\xi)]\quad\mbox{for all }\xi\in\R^d.
\end{equation}
Since $g$ is real-valued, $\widehat\phi$ is real-valued, and
\begin{equation*}
\overline{\widehat\mu(\xi)}=\widehat\mu(-\xi)\quad\mbox{ and }\quad\overline{\widehat\nu(\xi)}=\widehat\nu(-\xi)\qquad\mbox{ for all }\xi\in\R^d,
\end{equation*}
Plancherel's identity gives
\begin{equation}\label{e:plancherel}
\begin{aligned}
\int_{\R^d} h\dd(\mu_\lambda-\nu_\lambda)
&=\int_{\R^d}h(x)g(x){\dd x} = \int_{\R^d}\widehat{h}(\xi)\, \overline{\widehat{g}(\xi)}{\dd\xi} \\
&=\int_{\R^d}\widehat h(\xi)\,[\widehat\mu(-\xi)-\widehat\nu(-\xi)]\,\widehat\phi(\lambda\xi)\dd\xi,
\end{aligned}
\end{equation}
where the integrand in the last integral of \eqref{e:plancherel} is integrable, since
\begin{equation*}
\big|\widehat h(\xi)\,[\widehat\mu(-\xi)-\widehat\nu(-\xi)]\,\widehat\phi(\lambda\xi)\big|\le 2 |\widehat h(\xi)|\,\cdot |\widehat\phi(\lambda \xi)|\qquad\mbox{ for every }\xi\in\R^d,
\end{equation*}
and both factors belong to $L^2$.

Now we change to spherical coordinates $\xi=s\theta$ and use symmetry.
Due to $\widehat\phi(\lambda s\theta)=\widehat\phi(\lambda s)$ for all $s\in\R$ and all $\theta\in\Sph^{d-1}$, \eqref{e:radonfourier}, and \eqref{e:plancherel} we obtain
\begin{equation*}
\begin{aligned}
\int_{\R^d} h\dd(\mu_\lambda-\nu_\lambda)
=\frac12\int_{\Sph^{d-1}}\int_\R\widehat{u_\theta}(s)\,[\widehat\mu(-s\theta)-\widehat\nu(-s\theta)]\,\mathbf{m}_\lambda(s)\dd s\dd\theta,
\end{aligned}
\end{equation*}
where
\begin{equation*}
\mathbf{m}_\lambda(s):=|s|^{d-1}\widehat\phi(\lambda s)\qquad\mbox{for all }s\in\R.
\end{equation*}
By \eqref{eq:slice}, for all $\theta\in\Sph^{d-1}$ and $s\in\R$,
\begin{equation*}
\widehat\mu(-s\theta)=\int_\R e^{2\pi ist}\dd\mu^\theta(t),
\end{equation*}
and similarly for $\nu$
\begin{equation*}
\widehat\nu(-s\theta)=\int_\R e^{2\pi ist}\dd\nu^\theta(t).
\end{equation*}
Hence,
\begin{equation*}
\begin{aligned}
\int_{\R^d} h\dd(\mu_\lambda-\nu_\lambda)
=\frac12\int_{\Sph^{d-1}}\int_\R\widehat{u_\theta}(s)\,\left[\int_\R e^{2\pi ist}\dd\mu^\theta(t)-\int_\R e^{2\pi ist}\dd\nu^\theta(t)\right]\,\mathbf{m}_\lambda(s)\dd s\dd\theta.
\end{aligned}
\end{equation*}
Since
$\widehat{u_\theta}$ is bounded, and $\mathbf{m}_\lambda\in L^1$, Fubini's theorem in the variables $(s,t)$ yields
\begin{equation}\label{eq:repr}
\int_{\R^d} h\dd(\mu_\lambda-\nu_\lambda)=\frac12\int_{\Sph^{d-1}}\Big(\int_\R G_\theta(t)\dd(\mu^\theta-\nu^\theta)(t)\Big)\dd\theta,
\end{equation}
where, for all $\theta\in\Sph^{d-1}$ and $t\in\R$,
\begin{equation}\label{e:Gtheta}
G_\theta(t):=\int_\R\widehat{u_\theta}(s)\,\mathbf{m}_\lambda(s)\,e^{2\pi ist}\dd s.
\end{equation}

\noindent \emph{Step 3: } By Lemma~\ref{lem:kernel}, $\mathbf{k}_\lambda\in L^1$ and $\widehat{\mathbf{k}_\lambda}(s)=\mathbf{m}_\lambda(s)$ for all $s\in\R$. Thus, for every $\theta\in\Sph^{d-1}$, $u_\theta*\mathbf{k}_\lambda\in L^1$ has Fourier transform $\widehat{u_\theta}\cdot \mathbf{m}_\lambda\in L^1$, so $(u_\theta*\mathbf{k}_\lambda)(t)=G_\theta(t)$ for a.e.\ $t\in\R$. Both functions are continuous, since $u_\theta$ is bounded and Lipschitz by \eqref{e:uLip} and $\mathbf{k}_\lambda\in L^1$, so equality holds for all $t\in\R$, with $G_\theta$ as in \eqref{e:Gtheta}, and by \eqref{e:scaledmollifier} we obtain
\begin{equation}\label{e:GLip}
\begin{aligned}
|G_\theta(t_2)-G_\theta(t_1)|&\le\int_{\R}|u_\theta(t_2-v)-u_\theta(t_1-v)|\,|\mathbf{k}_\lambda(v)|\dd v\\
&\le M\,\omega_{d-1}\rho^{d-1}\,\|\mathbf{k}_\lambda\|_{L^1}\,|t_2-t_1|\\
&=M\,\omega_{d-1}\rho^{d-1} A\lambda^{-(d-1)}|t_2-t_1|\qquad \text{for all }t_1,t_2\in\R.
\end{aligned}
\end{equation}

\noindent \emph{Step 4: } By \eqref{e:KRlip} on $\R$ and \eqref{e:GLip}, for every $\theta\in\Sph^{d-1}$ we have
\begin{equation}\label{e:KRtheta}
\Big|\int_{\R} G_\theta\dd(\mu^\theta-\nu^\theta)\Big|\le M\,\omega_{d-1}\rho^{d-1} A\lambda^{-(d-1)}\mathcal W_1(\mu^\theta,\nu^\theta).
\end{equation}
Since
\begin{equation*}
\int_{\Sph^{d-1}}\mathcal W_1(\mu^\theta,\nu^\theta)\dd\theta=d\,\omega_d\,S,
\end{equation*}
\eqref{eq:repr} and \eqref{e:KRtheta} give
\begin{equation*}
\int_{\R^d} h\dd(\mu_\lambda-\nu_\lambda)\le\tfrac12\,d\,\omega_d\,M\omega_{d-1}\rho^{d-1}A\lambda^{-(d-1)}S,
\end{equation*}
which is \eqref{eq:key} by the definition of $c_A$ in \eqref{e:A}. This finishes the proof.
\end{proof}

\section{Proof of Theorem~\ref{thm:main1}}\label{sec:proof1}

In Section~\ref{sec:proof1}, we prove Theorem~\ref{thm:main1}. We start with the definition of the constants. For every $d\ge2$ and every $p>1$ we define
\begin{equation}\label{eq:Fdp}
\begin{gathered}
\varepsilon:=\frac{(d-1)(p-1)}d,\qquad D:=3\cdot2^{d-1}c_A,\qquad q:=\max\Big\{1,\frac8{3\Lambda2^p}\Big\},\\[1mm]
F_{d,p}:=d\,(d-1)^{-\frac{d-1}d}D^{\frac1d}(6\Lambda)^{\frac{d-1}d}\Big[1+\frac{q\,4^{p(d-1)/d}}{2^{\varepsilon}-1}\Big].
\end{gathered}
\end{equation}
Since $p>1$, we have $\varepsilon>0$ and $F_{d,p}<\infty$. Moreover,
\begin{equation*}
\lim_{p\downarrow1}\frac{2^\varepsilon-1}{\varepsilon\ln2}=1,
\end{equation*}
which yields \eqref{e:Fdpasympt} for every fixed $d\ge2$.

\begin{proof}[Proof of Theorem~\ref{thm:main1}]
For short, we write $S:=\SW_1(\mu,\nu)$ and recall the definition of $K$ in \eqref{e:Kdef}.
If $S=0$, then $\mu=\nu$ by Proposition~\ref{prop:metric}, and both sides of \eqref{e:main1} vanish. If $K=0$, then $\mu=\nu=\delta_0$, the Dirac measure at the origin, and again both sides of \eqref{e:main1} vanish. In the sequel, we assume $S,K>0$ and define
\begin{equation*}
\rho_j:=2^jK \qquad \mbox{ for every }\quad  j\ge 0.
\end{equation*}

\noindent \emph{Step 1: Localization by dyadic decomposition.}
Let $\psi:\R^d\to\R$ be an arbitrary $1$-Lipschitz function with $\psi(0)=0$. For all $y\in\R^d$ we define $\zeta_{-1}(y):=0$ and, for every $j\ge0$,
\begin{equation*}
\begin{gathered}
\zeta_j(y):=\min\{1,\max\{0,2-|y|/\rho_j\}\},\\
\chi_j(y): =\zeta_j(y)-\zeta_{j-1}(y),\qquad
h_j(y):=\psi(y) \cdot \chi_j(y).
\end{gathered}
\end{equation*}
Since $(\rho_j)_{j\ge0}$ is increasing, $(\zeta_j)_{j\ge0}$ is a pointwise nondecreasing sequence of functions with values in $[0,1]$. Hence $0\le\chi_j(y)\le1$ for every $j\ge0$ and all $y\in\R^d$, and
\begin{equation*}
\sum_{j=0}^{J}\chi_j(y)=\zeta_J(y)\to 1\qquad\mbox{ from below as }J\to\infty\quad\mbox{ for every }y\in\R^d.
\end{equation*}
By construction, $\supp h_0\subseteq B_{2\rho_0}$ and, for every $j\ge 1$, $\chi_j(y)=0$ for all $y\in\R^d$ with $|y|\le\rho_j/2$ or $|y|\ge2\rho_j$, so that
\begin{equation}\label{e:hjproperties}
\begin{aligned}
\supp h_j&\subseteq\{y\in\R^d:\,\rho_j/2\le|y|\le2\rho_j\}&&\text{for every }j\ge1,\\
|h_j(y)|&\le2\rho_j&&\text{for all }y\in\R^d\text{ and every }j\ge0.
\end{aligned}
\end{equation}
In the sequel, we show that
\begin{equation}\label{eq:sum}
\int_{\R^d}\psi\dd(\mu-\nu)=\int_{\R^d} \sum_{j\ge0}h_j\dd(\mu-\nu) = \sum_{j\ge0}\int_{\R^d} h_j\dd(\mu-\nu).
\end{equation}
We first show that for every $j\ge0$ the function $h_j$ is $3$-Lipschitz. Note that for every $j\ge0$ the function $\zeta_j$ has gradient of norm $1/\rho_j$ on $\{y\in\R^d:\,\rho_j<|y|<2\rho_j\}$ and is locally constant elsewhere (off the two spheres). Hence $|\nabla\chi_0(y)|\le\frac{1}{\rho_0}$ for a.e.\ $y\in\R^d$. For every $j\ge1$, on the inner annulus $\{y\in\R^d:\,\rho_j/2<|y|<\rho_j\}$ we have $\chi_j(y)=1-\zeta_{j-1}(y)$, while on the outer annulus $\{y\in\R^d:\,\rho_j<|y|<2\rho_j\}$ we have $\zeta_{j-1}(y)=0$ and $\chi_j(y)=\zeta_j(y)$. Hence
\begin{equation*}
\begin{aligned}
|\nabla\chi_j(y)|&=\frac1{\rho_{j-1}}=\frac{2}{\rho_j}&&\mbox{ if }\rho_j/2<|y|<\rho_j,\\
|\nabla\chi_j(y)|&=\frac1{\rho_j}&&\mbox{ if }\rho_j<|y|<2\rho_j,
\end{aligned}
\end{equation*}
and $\nabla\chi_j(y)=0$ for a.e.\ $y\in\R^d$ outside these two annuli. Since $|\psi(y)|\le|y|$ for all $y\in\R^d$, we get for every $j\ge1$
\begin{equation*}
\begin{aligned}
|\psi(y)||\nabla\chi_j(y)|&\le\rho_j\cdot\frac2{\rho_j}=2&&\mbox{ if }\rho_j/2<|y|<\rho_j,\\
|\psi(y)||\nabla\chi_j(y)|&\le2\rho_j\cdot\frac1{\rho_j}=2&&\mbox{ if }\rho_j<|y|<2\rho_j,
\end{aligned}
\end{equation*}
and for $j=0$ we have $|\psi(y)||\nabla\chi_0(y)|\le2\rho_0\cdot\frac1{\rho_0}=2$ for a.e.\ $y\in\R^d$. Therefore, for every $j\ge0$ and a.e.\ $y\in\R^d$,
\begin{equation}\label{e:gradhj}
|\nabla h_j(y)|\le\chi_j(y)|\nabla\psi(y)|+|\psi(y)||\nabla\chi_j(y)|\le3.
\end{equation}
By \eqref{e:gradhj}, $h_j$ is $3$-Lipschitz with $\supp h_j\subseteq B_{2\rho_j}$.

We continue with the proof of \eqref{eq:sum}. Note that for every $J\ge0$ we have
\begin{equation*}
\sum_{j=0}^J h_j(y)=\zeta_J(y)\psi(y)\qquad\mbox{ and }\qquad \Big|\sum_{j=0}^J h_j(y)\Big|=\zeta_J(y)|\psi(y)|\le|y|\quad\mbox{ for all } y\in\R^d,
\end{equation*}
and $\zeta_J(y)\psi(y)\to\psi(y)$ as $J\to\infty$ for every $y\in\R^d$, where the function $\R^d\ni y\mapsto|y|$ belongs to $L^1(\mu+\nu)$, since $\mu,\nu\in\mathcal P_1(\R^d)$. The dominated convergence theorem yields \eqref{eq:sum}. This shows Step~1.

\noindent\emph{Step 2: Localized mollification error.} Let $j\ge0$ and $\lambda>0$ be fixed, and let $X\sim\mu$ and $Z\sim\phi$ be independent as at the beginning of Subsection~\ref{sec:kernel}. In the sequel, we show that
\begin{equation}\label{e:molerr}
\Big|\int_{\R^d} h_j\dd\mu-\int_{\R^d} h_j\dd\mu_\lambda\Big|\le\mathbb E[|h_j(X)-h_j(X+\lambda Z)|]\le3\Lambda\lambda\,\mu(U_j),
\end{equation}
where
\begin{equation*}
U_j:=\{y\in\R^d:\operatorname{dist}(y,\supp h_j)\le\lambda\}
\end{equation*}
 is the $\lambda$-thickening of $\supp h_j$.
Since $|Z|\le1$ almost surely, the difference vanishes unless $X\in U_j$. By \eqref{e:gradhj}, $h_j$ is $3$-Lipschitz, and hence the difference under the expectation is at most $3\lambda|Z|\mathbf 1_{\{X\in U_j\}}$, where $\mathbf 1_{\{X\in U_j\}}$ denotes the indicator function of the event $\{X\in U_j\}$. By independence and $\mathbb E[|Z|]=\Lambda$ we obtain \eqref{e:molerr}. The estimate \eqref{e:molerr} also holds with $\nu$ and $\nu_\lambda$ in place of $\mu$ and $\mu_\lambda$, respectively.

We continue with the decomposition
\begin{equation}\label{e:splitting}
\begin{aligned}
\int_{\R^d} h_j\dd(\mu-\nu)={}&\int_{\R^d} h_j\dd(\mu_\lambda-\nu_\lambda)\\
&+\Big[\int_{\R^d} h_j\dd\mu-\int_{\R^d} h_j\dd\mu_\lambda\Big]-\Big[\int_{\R^d} h_j\dd\nu-\int_{\R^d} h_j\dd\nu_\lambda\Big].
\end{aligned}
\end{equation}
The second and the third summand on the right-hand side of \eqref{e:splitting} are bounded by \eqref{e:molerr}, and are estimated as follows. For $j=0$ we use $\mu(U_0)\le1$. For all $j\ge1$ and $\lambda\in(0,\rho_j/4]$ we have by \eqref{e:hjproperties} that $U_j\subseteq\{y\in\R^d:\,|y|\ge\rho_j/4\}$, so Markov's inequality gives
\begin{equation}\label{e:markovUj}
\mu(U_j)\le\Big(\frac{\rho_j}4\Big)^{-p}K^p,
\end{equation}
and \eqref{e:markovUj} also holds with $\nu$ in place of $\mu$.
To the first summand on the right-hand side of \eqref{e:splitting} we apply Proposition~\ref{prop:key} with $M=3$ and radius $2\rho_j$ and note that
\begin{equation}\label{e:Dconst}
c_A\cdot3\cdot(2\rho_j)^{d-1}=D\rho_j^{d-1}.
\end{equation}
By \eqref{eq:key}, \eqref{e:molerr}, \eqref{e:splitting}, \eqref{e:markovUj}, and \eqref{e:Dconst} we obtain
\begin{equation}\label{eq:shell}
\int_{\R^d} h_j\dd(\mu-\nu)\le a_j\lambda^{-(d-1)}+b_j\lambda,
\end{equation}
where
\begin{equation}
a_j=D\rho_j^{d-1}S\ \mbox{ for every } j\ge0,\qquad b_0=6\Lambda,\qquad b_j=6\Lambda\,4^pK^p\rho_j^{-p}\ \mbox{ for every } j\ge1.\label{e:ajbj}
\end{equation}
We point out that \eqref{eq:shell} holds for all $\lambda>0$ if $j=0$, and for all $\lambda\in(0,\rho_j/4]$ if $j\ge1$. This shows Step~2.

In Step~3, and following the strategy of \cite{BG24}, we optimize in $\lambda$. However, we optimize the locally mollified function on each annulus separately instead of carrying out a global optimization.

\noindent \emph{Step 3: Optimizing the localized mollification for each annulus.} For all $a,b>0$, the function $\lambda\mapsto a\lambda^{-(d-1)}+b\lambda$ is strictly convex on $(0,\infty)$ with minimizer
\begin{equation}\label{e:minimizer}\lambda_*=((d-1)a/b)^{1/d}.\end{equation}
Note that
\begin{equation*}
a\lambda_*^{-(d-1)}=\frac{b\lambda_*}{d-1},
\end{equation*}
and hence the minimum is given by
\begin{equation}
\Phi(a,b)=b\lambda_*\Big(1+\frac1{d-1}\Big)=d\,(d-1)^{-\frac{d-1}d}\,a^{\frac1d}\,b^{\frac{d-1}d}\ \ge\ b\lambda_* . \label{e:lowerminimumbound}
\end{equation}
We now take, for every $j\ge0$, $a= a_j$ and $b= b_j$, and set $\Phi_j=\Phi(a_j,b_j)$ with minimizer $\lambda_{*,j}$. For $j=0$, \eqref{eq:shell} with $\lambda=\lambda_{*,0}$ gives
\begin{equation}\label{e:h0bound}
\int_{\R^d} h_0\dd(\mu-\nu)\le\Phi_0.
\end{equation}

Let $j\ge1$. We distinguish two cases. If $\lambda_{*,j}\le\rho_j/4$, then \eqref{eq:shell} with $\lambda=\lambda_{*,j}$ gives
\begin{equation}\label{e:hjbound}
\int_{\R^d} h_j\dd(\mu-\nu)\le\Phi_j.
\end{equation}
If $\lambda_{*,j}>\rho_j/4$, we use the bound $|h_j(y)|\le2\rho_j$ for all $y\in\R^d$ from \eqref{e:hjproperties} combined with Markov's inequality
\begin{equation}\label{e:trivialbound}
\begin{aligned}
\Big|\int_{\R^d} h_j\dd(\mu-\nu)\Big|&\le2\rho_j\,(\mu+\nu)\big(\{y\in\R^d:\,|y|\ge\rho_j/2\}\big)\\
&\le2\rho_j\cdot2(\rho_j/2)^{-p}K^p=2^{p+2}K^p\rho_j^{1-p}.
\end{aligned}
\end{equation}
Combining \eqref{e:ajbj}, \eqref{e:minimizer}, and \eqref{e:lowerminimumbound}, we obtain
\begin{equation*}
\Phi_j\ge b_j\lambda_{*,j}>\frac{b_j\rho_j}4=\frac{3}{2}\Lambda\,4^pK^p\rho_j^{1-p},
\end{equation*}
so that
\begin{equation}\label{e:Upsilon}
2^{p+2}K^p\rho_j^{1-p}\le\frac{2^{p+2}}{\frac32\Lambda4^p}\,\Phi_j=\frac8{3\Lambda2^p}\,\Phi_j\le q\,\Phi_j .
\end{equation}
By \eqref{e:hjbound}, \eqref{e:trivialbound}, \eqref{e:Upsilon}, and $q\ge1$, in both cases we have
\begin{equation}\label{e:hjboundq}
\int_{\R^d} h_j\dd(\mu-\nu)\le q\,\Phi_j\qquad\mbox{ for every } j\ge1.
\end{equation}
 This shows Step~3.

\noindent \emph{Step 4: Summation.} Since $\rho_j=2^jK$, for every $j\ge1$ we have
\begin{equation}\label{e:Phij}
\begin{aligned}
\Phi_j&=d(d-1)^{-\frac{d-1}d}D^{\frac1d}(6\Lambda4^p)^{\frac{d-1}d}S^{\frac1d}K^{\frac{p(d-1)}d}\rho_j^{\frac{(d-1)(1-p)}d}\\
&=d(d-1)^{-\frac{d-1}d}D^{\frac1d}(6\Lambda4^p)^{\frac{d-1}d}\,K^{\frac{d-1}d}S^{\frac1d}\,2^{-j\varepsilon},
\end{aligned}
\end{equation}
because
\begin{equation*}
\frac{p(d-1)}d-\varepsilon=\frac{d-1}d,
\end{equation*}
and
\begin{equation}\label{e:Phi0}
\Phi_0=d(d-1)^{-\frac{d-1}d}D^{\frac1d}(6\Lambda)^{\frac{d-1}d}K^{\frac{d-1}d}S^{\frac1d}.
\end{equation}
Since $p>1$, we have
\begin{equation}\label{e:geom}
\sum_{j=1}^\infty 2^{-j\varepsilon}=\frac1{2^\varepsilon-1}<\infty.
\end{equation}
Combining \eqref{eq:Fdp}, \eqref{eq:sum}, \eqref{e:h0bound}, \eqref{e:hjboundq}, \eqref{e:Phij}, \eqref{e:Phi0}, and \eqref{e:geom} we obtain
\begin{equation}\label{e:final1}
\int_{\R^d}\psi\dd(\mu-\nu) = \sum_{j\ge0}\int_{\R^d} h_j\dd(\mu-\nu) \le\Phi_0+q\sum_{j\ge1}\Phi_j=F_{d,p}\,K^{\frac{d-1}d}S^{\frac1d}.
\end{equation}
Since the right-hand side of \eqref{e:final1} does not depend on $\psi$, taking the supremum over all $1$-Lipschitz functions $\psi:\R^d\to\R$ with $\psi(0)=0$ and using \eqref{eq:KR} we obtain \eqref{e:main1}. This finishes the proof.
\end{proof}

\section{Proof of Theorem~\ref{thm:compact}}\label{sec:compact}

In Section~\ref{sec:compact}, we prove Theorem~\ref{thm:compact}. We start with Lemma~\ref{lem:master}. The proof follows the scheme of \cite[Section~2.3]{D}, that is, mollification at a single scale $\lambda$ and optimization in $\lambda$, with Proposition~\ref{prop:key} in place of the estimates of \cite[Sections~2.3 and~2.4]{D}.

\begin{lemma}\label{lem:master}
Let $d\ge2$ and
\begin{equation*}
c_*:=c_A(d+2)\Big(1+\frac1d\Big)^{d-1}.
\end{equation*}
Then for all $\mu,\nu\in\mathcal P_1(\R^d)$ and all $T,\lambda>0$ it follows that
\begin{equation}\label{e:master}
\mathcal W_1(\mu,\nu)\le c_*\Big(\frac T\lambda\Big)^{d-1}\SW_1(\mu,\nu)+\int_{\{|y|>T\}}|y|\dd(\mu_\lambda+\nu_\lambda)(y)+2\Lambda\lambda .
\end{equation}
\end{lemma}
\begin{proof}
Note that for every $\lambda>0$, with $X\sim\mu$ and $Z\sim\phi$ independent as in Subsection~\ref{sec:kernel}, $(X,X+\lambda Z)$ is a coupling between $\mu$ and $\mu_\lambda$, which yields
\begin{equation}\label{e:Wmol}
\mathcal W_1(\mu,\mu_\lambda)\le\Lambda\lambda.
\end{equation}
The estimate \eqref{e:Wmol} also holds with $\nu$ and $\nu_\lambda$ in place of $\mu$ and $\mu_\lambda$, respectively. By the triangle inequality we have
\begin{equation}\label{e:molW1}
\mathcal W_1(\mu,\nu)\le \mathcal W_1(\mu_\lambda,\nu_\lambda)+2\Lambda\lambda .
\end{equation}

By \eqref{eq:KR}, it suffices to bound $\int_{\R^d}\psi\dd(\mu_\lambda-\nu_\lambda)$ uniformly over all $1$-Lipschitz functions $\psi:\R^d\to\R$ with $\psi(0)=0$. Let $\psi$ be such a function. Put $T_*=(1+\frac1d)T$ and
\begin{equation*}
\chi(y)=\min\Big\{1,\max\Big\{0,\frac{T_*-|y|}{T_*-T}\Big\}\Big\},\qquad h(y)=\chi(y)\psi(y)\qquad\mbox{ for all }y\in\R^d.
\end{equation*}
By construction, $\chi(y)=1$ for all $y\in B_T$, $\chi(y)=0$ for all $y\in\R^d\setminus B_{T_*}$, and $\Lip(\chi)=\frac dT$. Hence $h$ is Lipschitz with support in $B_{T_*}$, and
\begin{equation*}
\begin{aligned}
|\nabla h(y)|&\le1+T_*\frac dT=d+2&&\text{for a.e.\ }y\in\R^d,\\
|\psi(y)-h(y)|&=|\psi(y)|(1-\chi(y))\le|y|\,\mathbf 1_{\{|y|>T\}}&&\text{for all }y\in\R^d.
\end{aligned}
\end{equation*}
Hence
\begin{equation}\label{e:tailsplit}
\int_{\R^d}\psi\dd(\mu_\lambda-\nu_\lambda)\le\int_{\R^d} h\dd(\mu_\lambda-\nu_\lambda)+\int_{\{|y|>T\}}|y|\dd(\mu_\lambda+\nu_\lambda)(y),
\end{equation}
and Proposition~\ref{prop:key}, applied with $M=d+2$ and $\rho=T_*$, bounds the first term on the right-hand side of \eqref{e:tailsplit} by $c_*(T/\lambda)^{d-1}\SW_1(\mu,\nu)$. Taking the supremum over all such $\psi$ in \eqref{e:tailsplit} and using \eqref{eq:KR} and \eqref{e:molW1}, we obtain \eqref{e:master}. This finishes the proof.
\end{proof}

For every $d\ge2$ we define
\begin{equation}\label{eq:Cd}
C_d:=\frac{2d\Lambda}{d-1}\Big(\frac{(d-1)\,c_*}{2\Lambda}\Big)^{\frac1d}\Big(1+\frac{d-1}{d\Lambda}\Big)^{\frac{d-1}d}.
\end{equation}

\begin{proof}[Proof of Theorem~\ref{thm:compact}]
For short, we write $S=\SW_1(\mu,\nu)$. If $S=0$, then $\mu=\nu$ by Proposition~\ref{prop:metric}, and both sides of \eqref{e:compact} vanish. In the sequel, we assume $S>0$ and set $\eta:=\frac{d-1}{d\Lambda}$. For every $\lambda\in(0,\eta R]$, the measures $\mu_\lambda$ and $\nu_\lambda$ are supported in $B_{R+\lambda}$. Taking
\begin{equation*}
T=R+\lambda\le(1+\eta)R
\end{equation*}
in Lemma~\ref{lem:master}, the tail integral vanishes and we obtain, for every $\lambda\in(0,\eta R]$,
\begin{equation}\label{e:compactbound}
\mathcal W_1(\mu,\nu)\le \Delta_R\lambda^{-(d-1)}+2\Lambda\lambda,\qquad \Delta_R:=c_*(1+\eta)^{d-1}R^{d-1}S .
\end{equation}
The right-hand side of \eqref{e:compactbound} is strictly convex in $\lambda$ with minimizer
\begin{equation}\label{e:lamstarC}
\lambda_*=\Big(\frac{(d-1) \Delta_R}{2\Lambda}\Big)^{1/d},
\end{equation}
where
\begin{equation*}
\Delta_R\lambda_*^{-(d-1)}=\frac{2\Lambda\lambda_*}{d-1}.
\end{equation*}
The minimum is
\begin{equation}\label{e:minC}
2\Lambda\lambda_*\Big(1+\frac1{d-1}\Big)=\frac{2d\Lambda}{d-1}\lambda_*.
\end{equation} If $\lambda_*\le\eta R$, then \eqref{e:compactbound} with $\lambda=\lambda_*$ and \eqref{e:minC} give
\begin{equation*}
\mathcal W_1(\mu,\nu)\le\frac{2d\Lambda}{d-1}\lambda_*.
\end{equation*}
If $\lambda_*>\eta R$, we use the trivial upper bound
\begin{equation*}
\mathcal W_1(\mu,\nu)\le2R<\frac2\eta\lambda_*=\frac{2d\Lambda}{d-1}\lambda_*.
\end{equation*}
In both cases, by \eqref{eq:Cd}, the definition of $\Delta_R$ in \eqref{e:compactbound}, and \eqref{e:lamstarC},
\begin{equation*}
\mathcal W_1(\mu,\nu)\le\frac{2d\Lambda}{d-1}\lambda_*=C_dR^{\frac{d-1}d}S^{\frac1d}.
\end{equation*}
\end{proof}

We conclude Section~\ref{sec:compact} with a remark on the role of the dyadic decomposition of Section~\ref{sec:proof1}.

\begin{remark}\label{rem:single}
Let $d\ge2$, $p>1$, and $\mu,\nu\in\mathcal P_p(\R^d)$. Suppose one truncates at a single radius $T>0$ in Lemma~\ref{lem:master} and bounds the tail term in \eqref{e:master} by Markov's and Minkowski's inequalities,
\begin{equation}\label{e:singletail}
\int_{\{|y|>T\}}|y|\dd(\mu_\lambda+\nu_\lambda)(y)\le2\,T^{1-p}(K+\lambda)^p\qquad\text{for all } T,\lambda>0 .
\end{equation}
Inserting \eqref{e:singletail} in \eqref{e:master} and optimizing in $T$ and $\lambda$ gives only the exponent
\begin{equation}\label{e:singleexp}
\frac{p-1}{dp-1}<\frac1d.
\end{equation}
For odd $d$, the exponent in \eqref{e:singleexp} is the exponent of \cite[Theorem~3.1]{LM}, see \eqref{e:LM} with $r=1$, and the truncation at a single radius is the argument of \cite[Lemma~3.1]{BG24} and of the proof of \cite[Theorem~3.1]{LM}. The dyadic decomposition of Section~\ref{sec:proof1} removes this loss.
\end{remark}

\section{Proof of Theorem~\ref{thm:mainr}}\label{sec:r}

\begin{proof}[Proof of Theorem~\ref{thm:mainr}]
By Lemma~\ref{lem:W1Wr}(b), Theorem~\ref{thm:main1}, which applies since $p>r\ge1$, and Lemma~\ref{lem:W1Wr}(a),
\begin{equation}\label{e:Wrchain}
\begin{aligned}
\mathcal W_r(\mu,\nu)^r&\le \mathcal W_1(\mu,\nu)^\tau(2K)^{p(1-\tau)}\le\Big(F_{d,p}K^{\frac{d-1}d}\SW_1(\mu,\nu)^{\frac1d}\Big)^\tau(2K)^{p(1-\tau)}\\
&\le F_{d,p}^\tau\,2^{p(1-\tau)}K^{\tau\frac{d-1}d+p(1-\tau)}\,\SW_r(\mu,\nu)^{\frac\tau d}.
\end{aligned}
\end{equation}
Since $\tau+p(1-\tau)=r$, the exponent of $K$ equals $r-\frac\tau d$. Taking $r$-th roots in \eqref{e:Wrchain} and recalling $H_{d,r,p}$ from \eqref{e:tauG} gives
\begin{equation*}
\mathcal W_r(\mu,\nu)\le H_{d,r,p}\,K^{1-\frac\tau{dr}}\,\SW_r(\mu,\nu)^{\frac\tau{dr}}.
\end{equation*}
For $r=1$ we have $\tau=1$, $H_{d,1,p}=F_{d,p}$, and $\gamma=\frac1d$, so that \eqref{e:mainr} coincides with \eqref{e:main1}. Moreover, for every fixed $d\ge2$ and $r\ge1$,
\begin{equation*}
\frac{\partial\gamma}{\partial p}=\frac{r-1}{d\,r\,(p-1)^2}\ge0\quad\mbox{ for every }p>r,\qquad\mbox{ and }\qquad\lim_{p\to\infty}\gamma=\frac1{dr}.
\end{equation*}
This finishes the proof.
\end{proof}

\section{Proof of Theorem~\ref{thm:fourier}}\label{sec:fourier}

In Section~\ref{sec:fourier}, we prove Theorem~\ref{thm:fourier}. We start with Proposition~\ref{prop:keyfourier}, which is the Fourier analog of Proposition~\ref{prop:key}. For the uniform density on $B_1$ in place of $\phi$ and for the max-sliced distance $\mathcal M\SW_1(\mu,\nu)$ in place of $\mathcal Q(\mu,\nu)$, an estimate of the form \eqref{e:keyfourier} is contained in the proof of \cite[Theorem~1.1]{BG24}. In the normalization of the Fourier transform of this manuscript, \eqref{e:onedimfourier} for the projected measures improves the constant of \cite[Lemma~4.2]{BG24} by the factor $2$, and \eqref{e:gradplanch} is \cite[Lemma~4.1]{BG24}. For measures supported in a fixed ball, a related argument for the quadratic average over the directions is given in \cite[Remark~3.5]{Zighem}.

\begin{proposition}\label{prop:keyfourier}
Let $d\ge1$ and $\lambda,\rho,M>0$, and let $h:\R^d\to\R$ be Lipschitz continuous with $\supp h\subseteq B_\rho$ and $|\nabla h(x)|\le M$ for a.e.\ $x\in\R^d$. Then for all $\mu,\nu\in\mathcal P_1(\R^d)$ and every $\mathcal{Q}\in\{\mathcal D,\SW_{1,2}\}$ it follows that
\begin{equation}\label{e:keyfourier}
\Big|\int_{\R^d} h\dd(\mu_\lambda-\nu_\lambda)\Big|\le c_\phi\,M\Big(\frac\rho\lambda\Big)^{d/2}\mathcal{Q}(\mu,\nu),
\end{equation}
where $c_\phi$ is given in \eqref{e:Edp}.
\end{proposition}
\begin{proof}
\emph{Step 1: A one-dimensional Fourier bound.} Let $\xi\in\R^d\setminus\{0\}$ and $\theta_\xi:=\xi/|\xi|$. Since $\widehat\mu(\xi)=\int_{\R^d}e^{i\langle t,x\rangle}\dd\mu(x)$ with $t=-2\pi\xi$, the definition \eqref{e:Ddef} gives
\begin{equation*}
|\widehat\mu(\xi)-\widehat\nu(\xi)|\le2\pi|\xi|\,\mathcal D(\mu,\nu).
\end{equation*}
Moreover, by \eqref{eq:slice},
\begin{equation}\label{e:sliceabs}
\widehat\mu(\xi)=\widehat{\mu^{\theta_\xi}}(|\xi|),\qquad \widehat\nu(\xi)=\widehat{\nu^{\theta_\xi}}(|\xi|).
\end{equation}
For every coupling $\pi$ of $\mu^{\theta_\xi}$ and $\nu^{\theta_\xi}$, \eqref{e:sliceabs} and the inequality $|e^{ia}-e^{ib}|\le|a-b|$ for all $a,b\in\R$ give
\begin{equation*}
|\widehat\mu(\xi)-\widehat\nu(\xi)|\le\int_{\R\times\R}\big|e^{-2\pi i|\xi|a}-e^{-2\pi i|\xi|b}\big|\dd\pi(a,b)\le2\pi|\xi|\int_{\R\times\R}|a-b|\dd\pi(a,b).
\end{equation*}
Taking the infimum over all couplings, we obtain for every $\xi\in\R^d\setminus\{0\}$
\begin{equation}\label{e:onedimfourier}
|\widehat\mu(\xi)-\widehat\nu(\xi)|\le2\pi|\xi|\,\min\big\{\mathcal D(\mu,\nu),\,\mathcal W_1\big(\mu^{\theta_\xi},\nu^{\theta_\xi}\big)\big\}.
\end{equation}

\emph{Step 2: Plancherel.} As in \eqref{e:g} and \eqref{e:plancherel}, the measure $\mu_\lambda-\nu_\lambda$ has the real density $g=\phi_\lambda*(\mu-\nu)\in L^1\cap L^\infty$ with
\begin{equation*}
|\widehat g(\xi)|=|\widehat\phi(\lambda\xi)|\,|\widehat\mu(\xi)-\widehat\nu(\xi)|\qquad\mbox{ for all }\xi\in\R^d,
\end{equation*}
and
\begin{equation}\label{e:planchfourier}
\Big|\int_{\R^d} h\dd(\mu_\lambda-\nu_\lambda)\Big|=\Big|\int_{\R^d}\widehat h(\xi)\,\overline{\widehat g(\xi)}\dd\xi\Big|\le2\pi\int_{\R^d}|\xi|\,|\widehat h(\xi)|\,|\widehat\phi(\lambda\xi)|\,w(\xi)\dd\xi,
\end{equation}
where, by \eqref{e:onedimfourier}, we may take either $w(\xi)=\mathcal D(\mu,\nu)$ for all $\xi\ne0$, or $w(\xi)=\mathcal W_1(\mu^{\theta_\xi},\nu^{\theta_\xi})$ for all $\xi\ne0$, which is continuous on $\R^d\setminus\{0\}$ by Proposition~\ref{prop:metric}. Since $h$ is Lipschitz with compact support, we have
\begin{equation*}
\widehat{\partial_kh}(\xi)=2\pi i\,\xi_k\widehat h(\xi)\qquad\mbox{ for all } k=1,\dots,d,\ \xi\in\R^d,
\end{equation*}
and Plancherel's identity gives
\begin{equation}\label{e:gradplanch}
\int_{\R^d}|\xi|^2|\widehat h(\xi)|^2\dd\xi=\frac1{4\pi^2}\int_{\R^d}|\nabla h(x)|^2\dd x\le\frac{M^2\,\omega_d\,\rho^d}{4\pi^2}.
\end{equation}
Moreover,
\begin{equation}\label{e:phiplanch}
\int_{\R^d}|\widehat\phi(\lambda\xi)|^2\dd\xi=\lambda^{-d}\|\phi\|_{L^2(\R^d)}^2.
\end{equation}

\emph{Step 3: The case $\mathcal{Q}=\mathcal D$.} By the Cauchy--Schwarz inequality, \eqref{e:planchfourier} with $w(\xi)=\mathcal D(\mu,\nu)$, \eqref{e:gradplanch}, and \eqref{e:phiplanch},
\begin{equation*}
\Big|\int_{\R^d} h\dd(\mu_\lambda-\nu_\lambda)\Big|\le2\pi\,\mathcal D(\mu,\nu)\,\frac{M\,\omega_d^{1/2}\rho^{d/2}}{2\pi}\,\lambda^{-d/2}\|\phi\|_{L^2(\R^d)}=c_\phi\,M\Big(\frac\rho\lambda\Big)^{d/2}\mathcal D(\mu,\nu).
\end{equation*}

\emph{Step 4: The case $\mathcal{Q}=\SW_{1,2}$.} Since $\widehat\phi$ is radial, polar coordinates and \eqref{e:SW12def} give
\begin{equation*}
\begin{aligned}
\int_{\R^d}\mathcal W_1\big(\mu^{\theta_\xi},\nu^{\theta_\xi}\big)^2|\widehat\phi(\lambda\xi)|^2\dd\xi&=\int_{\Sph^{d-1}}\mathcal W_1(\mu^\theta,\nu^\theta)^2\dd\theta\int_0^\infty|\widehat\phi(\lambda s)|^2s^{d-1}\dd s\\
&=\SW_{1,2}(\mu,\nu)^2\int_{\R^d}|\widehat\phi(\lambda\xi)|^2\dd\xi,
\end{aligned}
\end{equation*}
where we used that
\begin{equation*}
\int_{\R^d}|\widehat\phi(\lambda\xi)|^2\dd\xi=d\,\omega_d\int_0^\infty|\widehat\phi(\lambda s)|^2s^{d-1}\dd s.
\end{equation*}
By the Cauchy--Schwarz inequality, \eqref{e:planchfourier} with $w(\xi)=\mathcal W_1(\mu^{\theta_\xi},\nu^{\theta_\xi})$, \eqref{e:gradplanch}, and \eqref{e:phiplanch}, we obtain \eqref{e:keyfourier} with $\mathcal{Q}=\SW_{1,2}$. This finishes the proof.
\end{proof}

\begin{proof}[Proof of Theorem~\ref{thm:fourier}]
\emph{Lower bounds.} The first inequality in \eqref{e:fourierlower} follows from Jensen's inequality, and the second one follows directly from \eqref{e:SW12def}. By \eqref{e:prodmap}, for every $\theta\in\Sph^{d-1}$ and every coupling $\pi$ of $\mu$ and $\nu$, the measure $(\theta^*\times\theta^*)_\#\pi$ couples $\mu^\theta$ and $\nu^\theta$, and $|\langle\theta,x-y\rangle|\le|x-y|$ for all $x,y\in\R^d$, so
\begin{equation*}
\mathcal W_1(\mu^\theta,\nu^\theta)\le\mathcal W_1(\mu,\nu)\qquad\mbox{ for every }\theta\in\Sph^{d-1},
\end{equation*}
which yields the third inequality. Finally, \eqref{e:onedimfourier} with $\xi=-t/(2\pi)$ for every $t\in\R^d\setminus\{0\}$ gives $\mathcal D(\mu,\nu)\le\mathcal M\SW_1(\mu,\nu)$.

\emph{Upper bound.} Let $\mathcal{Q}\in\{\mathcal D,\SW_{1,2},\mathcal M\SW_1\}$. Since $\mathcal D(\mu,\nu)\le\mathcal M\SW_1(\mu,\nu)$ and $\SW_{1,2}(\mu,\nu)\le\mathcal M\SW_1(\mu,\nu)$ by \eqref{e:fourierlower}, it suffices to show \eqref{e:fourierupper} for $\mathcal{Q}\in\{\mathcal D,\SW_{1,2}\}$. If $\mathcal{Q}(\mu,\nu)=0$, then $\mu=\nu$, by the uniqueness of the Fourier transform for $\mathcal{Q}=\mathcal D$, and by $\SW_1(\mu,\nu)\le\SW_{1,2}(\mu,\nu)$ and Proposition~\ref{prop:metric} for $\mathcal{Q}=\SW_{1,2}$, and both sides of \eqref{e:fourierupper} vanish. If $K=0$, then $\mu=\nu=\delta_0$. In the sequel, we assume $\mathcal{Q}(\mu,\nu)>0$ and $K>0$, and for short we write $S:=\mathcal{Q}(\mu,\nu)$.

We follow the proof of Theorem~\ref{thm:main1} in Section~\ref{sec:proof1} and keep its notation, with $S=\mathcal{Q}(\mu,\nu)$ in place of $S=\SW_1(\mu,\nu)$. Step~1 of Section~\ref{sec:proof1} does not use the dimension, so \eqref{eq:sum} holds, and for every $j\ge0$ the function $h_j$ is $3$-Lipschitz with $\supp h_j\subseteq B_{2\rho_j}$. In Step~2 of Section~\ref{sec:proof1}, we replace Proposition~\ref{prop:key} by Proposition~\ref{prop:keyfourier} with $M=3$ and radius $2\rho_j$, and obtain, by \eqref{e:molerr}, \eqref{e:splitting}, \eqref{e:markovUj}, and \eqref{e:keyfourier},
\begin{equation*}
\int_{\R^d} h_j\dd(\mu-\nu)\le a^*_j\lambda^{-\frac d2}+b_j\lambda,\qquad a^*_j:=c_\phi\cdot3\cdot(2\rho_j)^{d/2}S=D_*\rho_j^{d/2}S,
\end{equation*}
for all $\lambda>0$ if $j=0$, and for all $\lambda\in(0,\rho_j/4]$ if $j\ge1$, where $b_j$ is given in \eqref{e:ajbj}.
For all $a,b>0$, the function $\lambda\mapsto a\lambda^{-\frac d2}+b\lambda$ is strictly convex on $(0,\infty)$ with minimizer
\begin{equation}\label{e:lamstarfourier}
\lambda_*=\Big(\frac{d\,a}{2b}\Big)^{\frac2{d+2}}
\end{equation}
and minimum
\begin{equation}\label{e:minfourier}
\Phi^*(a,b)=b\lambda_*\Big(1+\frac2d\Big)=\frac{d+2}2\Big(\frac2d\Big)^{\frac d{d+2}}a^{\frac2{d+2}}b^{\frac d{d+2}}\ \ge\ b\lambda_*.
\end{equation}
Since \eqref{e:minfourier} gives $\Phi^*(a,b)\ge b\lambda_*$, Step~3 of Section~\ref{sec:proof1} applies verbatim with $\Phi_j^*:=\Phi^*(a_j^*,b_j)$ in place of $\Phi_j$ and with the minimizer \eqref{e:lamstarfourier} in place of \eqref{e:minimizer}, and yields
\begin{equation}\label{e:hjfourier}
\int_{\R^d}h_0\dd(\mu-\nu)\le\Phi^*_0\qquad\mbox{ and }\qquad\int_{\R^d}h_j\dd(\mu-\nu)\le q\,\Phi_j^*\quad\mbox{ for every } j\ge1.
\end{equation}
Since $\rho_j=2^jK$, for every $j\ge1$ we have
\begin{equation}\label{e:Phijfourier}
\Phi^*_j=\frac{d+2}2\Big(\frac2d\Big)^{\frac d{d+2}}D_*^{\frac2{d+2}}(6\Lambda4^p)^{\frac d{d+2}}\,K^{\frac d{d+2}}S^{\frac2{d+2}}\,2^{-j\varepsilon_*},
\end{equation}
because the exponents of $\rho_j$ and of $K$ satisfy
\begin{equation*}
\frac{d}{d+2}-\frac{pd}{d+2}=-\varepsilon_*\qquad\mbox{ and }\qquad\frac{pd}{d+2}-\varepsilon_*=\frac d{d+2}.
\end{equation*}
Since $\rho_0=K$ and $b_0=6\Lambda$ by \eqref{e:ajbj}, \eqref{e:minfourier} gives
\begin{equation}\label{e:Phi0fourier}
\Phi^*_0=\frac{d+2}2\Big(\frac2d\Big)^{\frac d{d+2}}D_*^{\frac2{d+2}}(6\Lambda)^{\frac d{d+2}}\,K^{\frac d{d+2}}S^{\frac2{d+2}}.
\end{equation}
Since $p>1$, we have $\varepsilon_*>0$ and
\begin{equation}\label{e:geomfourier}
\sum_{j=1}^\infty2^{-j\varepsilon_*}=\frac1{2^{\varepsilon_*}-1}<\infty.
\end{equation}
Combining \eqref{e:Edp}, \eqref{eq:sum}, \eqref{e:hjfourier}, \eqref{e:Phijfourier}, \eqref{e:Phi0fourier}, and \eqref{e:geomfourier}, we obtain for every $1$-Lipschitz function $\psi:\R^d\to\R$ with $\psi(0)=0$
\begin{equation*}
\int_{\R^d}\psi\dd(\mu-\nu)\le\Phi^*_0+q\sum_{j\ge1}\Phi^*_j=E_{d,p}\,K^{\frac d{d+2}}S^{\frac2{d+2}}.
\end{equation*}
Taking the supremum over all such $\psi$ and using \eqref{eq:KR}, we obtain \eqref{e:fourierupper}. This finishes the proof.
\end{proof}

\appendix
\section{Basic properties of \texorpdfstring{$\SW_p$}{SW\_p}}\label{sec:basic}

In Appendix~\ref{sec:basic}, we verify that the sliced Wasserstein distance is a metric and that it is bounded above by the Wasserstein distance.
These properties are shown in \cite[Section~5.1]{Bonnotte}.
For completeness of the presentation, we provide the proofs and compute the constant $\kappa_{d,p}$ in \eqref{e:cdp}.

\begin{proposition}[{\cite[Proposition~5.1.2]{Bonnotte}}]\label{prop:metric}
Let $d\ge1$ and $p\ge1$. Then for all $\mu,\nu\in\mathcal P_p(\R^d)$ the map $\Sph^{d-1}\ni\theta\mapsto \mathcal W_p(\mu^\theta,\nu^\theta)$ is Lipschitz continuous, so $\SW_p(\mu,\nu)<\infty$. Moreover, $\SW_p$ is a metric on $\mathcal P_p(\R^d)$.
\end{proposition}
\begin{proof}
\emph{Continuity.} Let $\mu,\nu\in\mathcal P_p(\R^d)$ and $\theta,\theta'\in\Sph^{d-1}$. The synchronous coupling of $\mu^\theta$ and $\mu^{\theta'}$, that is, the law of $(\langle\theta,X\rangle,\langle\theta',X\rangle)$ with $X\sim\mu$, yields
\begin{equation}\label{e:synch}
\mathcal W_p(\mu^\theta,\mu^{\theta'})\le\Big(\int_{\R^d}|\langle\theta-\theta',x\rangle|^p\dd\mu(x)\Big)^{1/p}\le|\theta-\theta'|\,\mom_p(\mu)^{1/p}.
\end{equation} By the triangle inequality for $\mathcal W_p$ on $\mathcal P_p(\R)$ and \eqref{e:synch}, applied to $\mu$ and to $\nu$,
\begin{equation}\label{e:contW}
\big|\mathcal W_p(\mu^\theta,\nu^\theta)-\mathcal W_p(\mu^{\theta'},\nu^{\theta'})\big|
\le|\theta-\theta'|\big(\mom_p(\mu)^{1/p}+\mom_p(\nu)^{1/p}\big).
\end{equation}
By \eqref{e:contW}, $\theta\mapsto \mathcal W_p(\mu^\theta,\nu^\theta)$ is continuous on the compact set $\Sph^{d-1}$, hence bounded, so $\SW_p(\mu,\nu)<\infty$.

\emph{Triangle inequality.} Let $\mu,\nu,\sigma\in\mathcal P_p(\R^d)$ be arbitrary. By the triangle inequality for $\mathcal W_p$ on $\mathcal P_p(\R)$,
\begin{equation*}
0\le \mathcal W_p(\mu^\theta,\sigma^\theta)\le \mathcal W_p(\mu^\theta,\nu^\theta)+\mathcal W_p(\nu^\theta,\sigma^\theta)\qquad\mbox{ for all }\theta \in \Sph^{d-1},
\end{equation*}
and Minkowski's inequality in $L^p(\Sph^{d-1},(d\,\omega_d)^{-1}\dd\theta)$ gives
\begin{equation*}
\SW_p(\mu,\sigma)\le\SW_p(\mu,\nu)+\SW_p(\nu,\sigma).
\end{equation*}
Symmetry and $\SW_p(\mu,\mu)=0$ follow directly from the definition.

\emph{Definiteness.} Let $\mu,\nu\in\mathcal P_p(\R^d)$ with $\SW_p(\mu,\nu)=0$. Then the continuous nonnegative function $\Sph^{d-1}\ni\theta\mapsto \mathcal W_p(\mu^\theta,\nu^\theta)^p$ has zero integral. Since the surface measure charges every nonempty open subset of $\Sph^{d-1}$, the function vanishes identically, i.e., $\mu^\theta=\nu^\theta$ for every $\theta\in\Sph^{d-1}$, because $\mathcal W_p$ is a metric on $\mathcal P_p(\R)$. By \eqref{eq:slice},
\begin{equation*}
\widehat\mu(s\theta)=\widehat\nu(s\theta)\qquad\mbox{ for all } s\in\R,\ \theta\in\Sph^{d-1},
\end{equation*}
that is, $\widehat\mu(\xi)=\widehat\nu(\xi)$ for all $\xi\in\R^d$, and $\mu=\nu$ by uniqueness of the Fourier transform of finite measures. This finishes the proof.
\end{proof}

We continue with the upper bound of the sliced Wasserstein distance in terms of the Wasserstein distance.
\begin{proposition}[{\cite[Proposition~5.1.3]{Bonnotte}}]\label{prop:upper}
Let $d\ge1$ and $p\ge1$. Then for all $\mu,\nu\in\mathcal P_p(\R^d)$ it follows that
\begin{equation*}
\SW_p(\mu,\nu)^p\le \kappa_{d,p}\cdot \mathcal W_p(\mu,\nu)^p,
\end{equation*}
where
\begin{equation}\label{e:cdp}
\kappa_{d,p}=\fint_{\Sph^{d-1}}|\theta_1|^p\dd\theta=\frac{\Gamma(\frac d2)\,\Gamma(\frac{p+1}2)}{\sqrt\pi\,\Gamma(\frac{d+p}2)}\le1 .
\end{equation}
Here $\theta_1=\langle\theta,e_1\rangle$ denotes the first coordinate of $\theta\in\Sph^{d-1}$.
\end{proposition}
\begin{proof}
Let $\pi$ be an optimal coupling of $\mu$ and $\nu$. For every $\theta\in\Sph^{d-1}$, the measure $(\theta^*\times\theta^*)_\#\pi$, where
\begin{equation}\label{e:prodmap}
(\theta^*\times\theta^*)(x,y):=(\langle\theta,x\rangle,\langle\theta,y\rangle)\qquad\mbox{ for all } x,y\in\R^d,
\end{equation}
couples $\mu^\theta$ and $\nu^\theta$, so
\begin{equation*}
\mathcal W_p(\mu^\theta,\nu^\theta)^p\le\int_{\R^d\times\R^d}|\langle\theta,x-y\rangle|^p\dd\pi(x,y).
\end{equation*} Let $z\in\R^d$. If $z=0$, both sides of \eqref{e:rotinv} vanish. If $z\ne0$, we choose an orthogonal matrix $O$ with $O^{\mathsf T}z=|z|e_1$. The invariance of the surface measure under $O$ gives
\begin{equation}\label{e:rotinv}
\fint_{\Sph^{d-1}}|\langle\theta,z\rangle|^p\dd\theta=|z|^p\fint_{\Sph^{d-1}}|\theta_1|^p\dd\theta=\kappa_{d,p}|z|^p.
\end{equation}
Averaging over $\theta$ and using Tonelli's theorem,
\begin{equation*}
\SW_p(\mu,\nu)^p\le \kappa_{d,p}\int_{\R^d\times\R^d}|x-y|^p\dd\pi(x,y)=\kappa_{d,p}\mathcal W_p(\mu,\nu)^p.
\end{equation*}

For the value of $\kappa_{d,p}$, let $\Xi$ be a standard Gaussian vector in $\R^d$. Then $\Xi/|\Xi|$ is uniform on $\Sph^{d-1}$ and independent of $|\Xi|$, so
\begin{equation*}
\kappa_{d,p}=\frac{\mathbb E[|\Xi_1|^p]}{\mathbb E[|\Xi|^p]},
\end{equation*}
where $\Xi_1=\langle\Xi,e_1\rangle$ denotes the first coordinate of $\Xi$.
Since $\Xi_1\sim N(0,1)$, the standard normal distribution on $\R$, and $|\Xi|^2\sim\chi^2_d$, the chi-squared distribution with $d$ degrees of freedom, that is, the law of the sum of the squares of $d$ independent standard normal random variables,
\begin{equation*}
\mathbb E[|\Xi_1|^p]=\frac{2^{p/2}\Gamma(\frac{p+1}2)}{\sqrt\pi},\qquad \mathbb E[|\Xi|^p]=\frac{2^{p/2}\Gamma(\frac{d+p}2)}{\Gamma(\frac d2)}.
\end{equation*} Finally, $\kappa_{d,p}\le1$ because $|\theta_1|\le1$ for all $\theta\in\Sph^{d-1}$.
\end{proof}

Lemma~\ref{lem:W1Wr}(a) is contained in \cite[Corollary~3.4]{LM}, and Lemma~\ref{lem:W1Wr}(b) is \cite[Lemma~3.3]{LM} for the orders $1$ and $r$. For completeness, we include the proofs.
\begin{lemma}\label{lem:W1Wr}
Let $d\ge1$, $1\le r<p<\infty$, and $\tau=\frac{p-r}{p-1}\in(0,1]$. Then for all $\mu,\nu\in\mathcal P_p(\R^d)$, with $K=K_p(\mu,\nu)$, it follows that
\begin{flalign}
\textup{(a)}&& \SW_1(\mu,\nu)&\le\SW_r(\mu,\nu), &&\label{e:W1Wra}\\
\textup{(b)}&& \mathcal W_r(\mu,\nu)^r&\le \mathcal W_1(\mu,\nu)^{\tau}\,(2K)^{p(1-\tau)}. &&\label{e:W1Wrb}
\end{flalign}
\end{lemma}
\begin{proof}
(a) For all $\sigma_1,\sigma_2\in\mathcal P_r(\R)$ we have
\begin{equation*}
\mathcal W_1(\sigma_1,\sigma_2)\le \mathcal W_r(\sigma_1,\sigma_2)
\end{equation*}
by Jensen's inequality applied to any coupling, and Jensen's inequality on $(\Sph^{d-1},\allowbreak(d\,\omega_d)^{-1}\dd\theta)$ gives
\begin{equation*}
\fint_{\Sph^{d-1}} \mathcal W_1(\mu^\theta,\nu^\theta)\dd\theta\le\Big(\fint_{\Sph^{d-1}} \mathcal W_r(\mu^\theta,\nu^\theta)^r\dd\theta\Big)^{1/r},
\end{equation*}
which is \eqref{e:W1Wra}.

\noindent(b) If $\tau=1$, then $r=1$ and \eqref{e:W1Wrb} holds with equality. Let $\tau\in(0,1)$. Let $\pi$ be an optimal coupling for $\mathcal W_1$. It is admissible for $\mathcal W_r$, so
\begin{equation}\label{e:Wrcoupling}
\mathcal W_r(\mu,\nu)^r\le\int_{\R^d\times\R^d}|x-y|^r\dd\pi(x,y).
\end{equation}
Since
\begin{equation*}
r=\tau\cdot1+(1-\tau)p,
\end{equation*}
H\"older's inequality with exponents $\frac1\tau$ and $\frac1{1-\tau}$ gives
\begin{equation}\label{e:holder}
\int_{\R^d\times\R^d}|x-y|^r\dd\pi(x,y)\le\Big(\int_{\R^d\times\R^d}|x-y|\dd\pi(x,y)\Big)^\tau\Big(\int_{\R^d\times\R^d}|x-y|^p\dd\pi(x,y)\Big)^{1-\tau}.
\end{equation}
Moreover, by the convexity of $z\mapsto|z|^p$,
\begin{equation*}
\int_{\R^d\times\R^d}|x-y|^p\dd\pi(x,y)\le2^{p-1}(\mom_p(\mu)+\mom_p(\nu))\le2^pK^p,
\end{equation*}
which together with \eqref{e:Wrcoupling} and \eqref{e:holder} gives \eqref{e:W1Wrb}.
\end{proof}

\begin{lemma}\label{lem:truncado}
Let $d\ge2$, $1<r<\infty$ with $r\ne\frac{d+2}2$. Let $\alpha_r$ be given in \eqref{e:Zighem}, and fix $p>\frac r{\alpha_r}$. We set
\begin{equation*}
\widetilde\gamma:=\frac{\alpha_r p-r}{p-r}\in(0,\alpha_r).
\end{equation*}
Then there exists a constant $C>0$, depending only on $d$, $r$, and $p$, such that for all $\mu,\nu\in\mathcal P_p(\R^d)$, with $K=K_p(\mu,\nu)$ given in \eqref{e:Kdef},
\begin{equation*}
\mathcal W_r(\mu,\nu)\le C\,K^{1-\widetilde\gamma}\,\SW_r(\mu,\nu)^{\widetilde\gamma}.
\end{equation*}
\end{lemma}

\begin{proof}
If $K=0$ or $\SW_r(\mu,\nu)=0$, then $\mu=\nu$ by Proposition~\ref{prop:metric}, and both sides vanish. In the sequel, we assume $K>0$ and $S:=\SW_r(\mu,\nu)>0$. For every $R>0$ let $\pi_R:\R^d\to B_R$ be the radial projection, that is,
\begin{equation*}
\pi_R(x)=x\quad\mbox{ for all }x\in B_R\qquad\mbox{ and }\qquad\pi_R(x)=\frac{Rx}{|x|}\quad\mbox{ for all }x\in\R^d\setminus B_R,
\end{equation*}
and set
\begin{equation*}
\mu_R:=(\pi_R)_\#\mu\qquad\mbox{ and }\qquad\nu_R:=(\pi_R)_\#\nu,
\end{equation*}
which are supported in $B_R$.

\emph{Step 1: Truncation error.} We have
\begin{equation*}
\begin{aligned}
|x-\pi_R(x)|&\le|x|\,\mathbf 1_{\{|x|>R\}}&&\mbox{ for all }x\in\R^d,\\
|x|^r&\le R^{r-p}|x|^p&&\mbox{ for all }x\in\R^d\mbox{ with }|x|>R.
\end{aligned}
\end{equation*}
Hence the coupling $(X,\pi_R(X))$ with $X\sim\mu$ yields
\begin{equation*}
\mathcal W_r(\mu,\mu_R)^r\le\int_{\{|x|>R\}}|x|^r\dd\mu(x)\le R^{r-p}K^p,\qquad\mbox{ that is, }\quad\mathcal W_r(\mu,\mu_R)\le R^{1-\frac pr}K^{\frac pr},
\end{equation*}
and the same bound holds with $\nu$ and $\nu_R$ in place of $\mu$ and $\mu_R$.

\emph{Step 2: Sliced distance of the truncated measures.} By Propositions~\ref{prop:metric} and~\ref{prop:upper}, $\SW_r$ satisfies the triangle inequality and
\begin{equation*}
\SW_r(\sigma_1,\sigma_2)\le\mathcal W_r(\sigma_1,\sigma_2)\qquad\mbox{ for all }\sigma_1,\sigma_2\in\mathcal P_r(\R^d).
\end{equation*}
Together with Step~1 we obtain
\begin{equation*}
\SW_r(\mu_R,\nu_R)\le S+\SW_r(\mu,\mu_R)+\SW_r(\nu,\nu_R)\le S+2R^{1-\frac pr}K^{\frac pr}.
\end{equation*}

\emph{Step 3: The bound of \cite{Zighem} on $B_R$.} Since $r\ne\frac{d+2}2$, by \cite[Theorem~1.1]{Zighem} there exists a constant $C_0>0$, depending only on $d$ and $r$, such that
\begin{equation*}
\mathcal W_r(\sigma_1,\sigma_2)\le C_0\SW_r(\sigma_1,\sigma_2)^{\alpha_r}\qquad\mbox{ for all probability measures }\sigma_1,\sigma_2\mbox{ supported in }B_1.
\end{equation*}
For all $\sigma_1,\sigma_2\in\mathcal P_r(\R^d)$, let $\sigma_i^R$ denote the image of $\sigma_i$ under the map $x\mapsto Rx$ for $i\in\{1,2\}$. Then
\begin{equation*}
\mathcal W_r(\sigma_1^R,\sigma_2^R)=R\,\mathcal W_r(\sigma_1,\sigma_2)\qquad\mbox{ and }\qquad\SW_r(\sigma_1^R,\sigma_2^R)=R\,\SW_r(\sigma_1,\sigma_2).
\end{equation*}
Applying the bound of \cite[Theorem~1.1]{Zighem} to the images of $\mu_R$ and $\nu_R$ under the map $x\mapsto x/R$, we obtain
\begin{equation*}
\mathcal W_r(\mu_R,\nu_R)\le C_0R^{1-\alpha_r}\SW_r(\mu_R,\nu_R)^{\alpha_r}.
\end{equation*}

\emph{Step 4: Choice of $R$.} By the triangle inequality and Steps~1--3, for every $R>0$,
\begin{equation*}
\mathcal W_r(\mu,\nu)\le2R^{1-\frac pr}K^{\frac pr}+C_0R^{1-\alpha_r}\big(S+2R^{1-\frac pr}K^{\frac pr}\big)^{\alpha_r}.
\end{equation*}
We choose
\begin{equation*}
R:=K^{\frac p{p-r}}S^{-\frac r{p-r}},\qquad\mbox{ so that }\qquad R^{1-\frac pr}K^{\frac pr}=S
\end{equation*}
and
\begin{equation*}
R^{1-\alpha_r}S^{\alpha_r}=K^{\frac{p(1-\alpha_r)}{p-r}}S^{\alpha_r-\frac{r(1-\alpha_r)}{p-r}}=K^{1-\widetilde\gamma}S^{\widetilde\gamma}.
\end{equation*}
Hence
\begin{equation*}
\mathcal W_r(\mu,\nu)\le2S+3^{\alpha_r}C_0K^{1-\widetilde\gamma}S^{\widetilde\gamma}.
\end{equation*}
Moreover, by Proposition~\ref{prop:upper}, the convexity of $z\mapsto|z|^r$, and Jensen's inequality,
\begin{equation*}
S\le\mathcal W_r(\mu,\nu)\le\big(2^{r-1}(\mom_r(\mu)+\mom_r(\nu))\big)^{\frac1r}\le2K,
\end{equation*}
so that
\begin{equation*}
S=S^{1-\widetilde\gamma}S^{\widetilde\gamma}\le(2K)^{1-\widetilde\gamma}S^{\widetilde\gamma}.
\end{equation*}
This yields the statement with
\begin{equation*}
C=2^{2-\widetilde\gamma}+3^{\alpha_r}C_0.
\end{equation*}
\end{proof}

\section*{Declarations}\addcontentsline{toc}{section}{Declarations}

\noindent\emph{Acknowledgments:} G.~Barrera would like to express their gratitude to the Center for Mathematical Analysis, Geometry and Dynamical Systems CAMGSD and Instituto Superior T\'ecnico (IST), Lisbon,
for all the facilities used during this work.
M.~A.~H\"ogele acknowledges the CAMGSD at IST Lisbon for the kind hospitality during a secondment of the LiBERA project in June--July 2025.
G.~Barrera acknowledges the Universidad de los Andes UNIANDES, Bogot\'a, Colombia, for the kind hospitality during a secondment of the LiBERA project in July and September 2026.

\smallskip
\noindent\emph{Conflict of interest:} The authors declare that they have no conflict of interest.

\smallskip
\noindent\emph{Authors' contributions:} All authors have contributed equally to the paper.

\smallskip
\noindent\emph{Ethical approval:} Not applicable.

\smallskip
\noindent\emph{Funding:}
G.~Barrera and M.~A.~H\"ogele were partially supported by the European Union's Horizon Europe research and innovation programme under the Marie Sk\l{}odowska-Curie Actions Staff Exchanges (Grant agreement No.~101183168 -- LiBERA, Call: HORIZON-MSCA-2023-SE-01).
G.~Barrera was partially funded by Funda\c{c}\~ao para a Ci\^encia e Tecnologia (FCT), Portugal, and the Recovery and Resilience Plan (PRR) through projects UID/04459/2025 (DOI: 10.54499/UID/04459/2025) and UID/PRR/04459/2025 (DOI: 10.54499/UID/PRR/04459/2025).
M.~A.~H\"ogele was supported by the project ``Quantitative Borel-Cantelli, the cutoff phenomenon and first exit problems for heavy-tailed diffusions''
(INV-2026-244-4241)
of the School of Sciences (Facultad de Ciencias) at Universidad de los Andes, Bogot\'a, Colombia.

\smallskip
\noindent\emph{Disclaimer:} Funded by the European Union. Views and opinions expressed are however those of the author(s) only and do not necessarily reflect those of the European Union or the European Education and Culture Executive Agency (EACEA). Neither the European Union nor EACEA can be held responsible for them.

\smallskip
\noindent\emph{Disclaimer: Usage of AI.} During the preparation of this manuscript, the authors combined Anthropic's Claude and OpenAI's ChatGPT to assist with language verification, mathematical checking, and (adversarial) revisions of the proofs.
All revisions/suggestions were verified and approved by the authors, and the authors take full responsibility for the final version of the manuscript.

\newpage
\tableofcontents

\end{document}